\documentclass[a4paper,12pt]{amsart}

\usepackage{graphics,graphicx}
\usepackage{tikz}

\usepackage[utf8]{inputenc}
\usepackage[T1]{fontenc}
\usepackage{amssymb}
\usepackage[sb]{libertine}
\usepackage[frenchmath]{libertinust1math}
\usepackage{calrsfs}

\newtheorem{mthm}{Theorem}
\newtheorem{mcor}[mthm]{Corollary}

\newtheorem{thm}{Theorem}[section]

\newtheorem{lem}[thm]{Lemma}
\newtheorem{prop}[thm]{Proposition}

\theoremstyle{definition}

\theoremstyle{remark}
\newtheorem{rem}[thm]{Remark}

\DeclareMathOperator{\Ric}{Ric}
\DeclareMathOperator{\Scal}{Scal}

\begin{document}

\title{A construction of Einstein-Maxwell instantons}

\author{Olivier Biquard \and Paul Gauduchon}
\address{Sorbonne Université, Université Paris-Cité, CNRS, IMJ-PRG, F-75005 Paris}
\email{olivier.biquard@sorbonne-universite.fr}

\address{École Polytechnique, CNRS, CMLS, F-91120 Palaiseau}
\email{paul.gauduchon@polytechnique.edu}


\begin{abstract}
  We construct new Einstein-Maxwell instantons which are not Kähler, using toric Hermitian geometry in dimension 4. This is a sequel to our study of toric Hermitian gravitational instantons \cite{BiqGau23}, but in sharp contrast with Hermitian gravitational instantons, Hermitian Einstein-Maxwell instantons are abundant and we construct such instantons, both AF and ALF, with infinitely many different topologies.
\end{abstract}

\maketitle

\section*{Introduction}
The Einstein-Maxwell equations are a version of the gravitational equations which takes in account the interaction with an electromagnetic field. The Euclidean Einstein-Maxwell equations take the form, for a Riemannian manifold $(M^4,g)$ equipped with a 2-form $F$,
\begin{equation}
  \label{eq:1}
  dF=0, \quad d^*F=0, \quad (\Ric+F\circ F)_0 = 0.
\end{equation}
The index $0$ means the trace free part, and $F\circ F$ is the square of $F$, seen as an antisymmetric endomorphism of the tangent bundle. The two first equations mean that $F$ is a harmonic 2-form on $(M,g)$; the last equation is a twist of the Einstein equation by $F$, it actually implies that the scalar curvature of $g$ is constant, see \cite{LeB15}.

Few constructions of solutions of Einstein-Maxwell equations are known, beyond Kähler examples (constant scalar curvature Kähler metrics are automatically Einstein-Maxwell). On one hand, there are explicit formulas coming from physics for Einstein-Maxwell instantons, generalizing gravitational instantons which are Ricci flat: these are the Reissner-Nordström metrics, Kerr-Newman metrics, Brill metrics, or more recently Araneda-Dunajski metrics \cite{AraDun25}. They actually deform the Schwarzschild, Kerr, Taub-bolt or Chen-Teo gravitational instantons. On the other hand, there are constructions using complex geometry for Einstein-Maxwell metrics which are Hermitian, see for example \cite{LeB15,ApoMas19}.

The aim of this article is to give a general construction of all toric Hermitian Einstein-Maxwell instantons. We prove a 1:1 correspondence between toric Hermitian Einstein-Maxwell instantons and polytopes satisfying a certain condition (slightly weaker than being a Delzant polytope). There are infinitely many topologically different polytopes satisfying this condition, and therefore Hermitian Einstein-Maxwell instantons with infinitely many different topologies. Of course this includes the four above known examples.

We say that a metric $g$ is ALF (Asymptotically Locally Flat) if it is locally at infinity asymptotic to the product $\mathbb{R}^3\times S^1$, see section \ref{sec:behav-near-bound}. The end of $g$ is then diffeomorphic to $(R,+\infty)\times L$ with $L$ being $S^1\times S^2$ or a finite quotient of $S^3$. In the first case the metric is said to be AF.

Fix a lattice $\Lambda\subset\mathbb{R}^2$. We give a polygon in the plane $(\mathbb{R}^2)^*$ by its successive vertices $p_0$, $p_1$,...,$p_{d+1}$, with positive orientation. We say that the edge $[p_i,p_{i+1}]$ is integral if it has an integral normal vector (in $\Lambda$), then the outward integral normal is the primitive normal $v_i\in\Lambda$ which points outward. The Delzant condition \cite{Del88} is that $(v_i,v_{i+1})$ is an integral basis of $\Lambda$. Our main theorem gives a correspondence between Einstein-Maxwell instantons and polygons satisfying the Delzant outside the edge $[p_{d+1},p_0]$, which will represent the infinity of our manifolds (so we will call it the `edge at infinity'):

\begin{mthm}\label{thA}
  There is a 1:1 correspondence between
  \begin{itemize}
    \item non Kähler toric ALF Hermitian Einstein-Maxwell instantons, up to homothety;
    \item bounded convex polygons $P=(p_0,p_1,...,p_{d+1})$, up to homothety and isomorphism, such that:
      \begin{enumerate}
      \item for any $i\in\{0,...,d\}$, the edge $[p_i,p_{i+1}]$ is integral, that is admits an integral outward normal $v_i$;
      \item the Delzant condition is satisfied at the vertices $p_1$,...,$p_d$, that is $(v_{i-1},v_i)$ is an integral basis for each $i=1...d$;
      \item the vector $v_0+v_d$ is normal to the last edge $[p_{d+1},p_0]$.
      \end{enumerate}
  \end{itemize}
\end{mthm}
In particular all Delzant polytopes satisfy these conditions, so there are infinitely many forms of polytopes satisfying these conditions, and therefore infinitely many topologically distinct ALF Einstein-Maxwell instantons. But our condition is weaker: we do not require the Delzant condition at $p_0$ and $p_{d+1}$. If $v_0+v_d=0$, there is no condition at all, so the edge at infinity needs not be integral or rational (this corresponds to AF instantons). If $v_0+v_d\neq0$, we do not require it to be primitive, so $p_0$ and $p_{d+1}$ correspond to orbifold points in a compactification.

The polytope in the theorem is actually the moment polytope of a Kähler metric $g_K$ which is conformal to the Einstein-Maxwell metric: $g_K=x_1^2g$, where $x_1$ is an affine equation of the edge at infinity. It has Poincaré behavior at the edge at infinity. Observe that there is no constraint on the lengths of the edges, which means that the polytopes with given normals are parameterized exactly by the possible Kähler classes (maybe in some generalized sense because of infinity, see section \ref{sec:nonzero-slope}).

The correspondence is proved via a bijection with a combinatorial object, in the spirit of \cite{BiqGau23}, consisting of certain pairs $(f,\phi)$ of positive functions on $\mathbb{R}$: a piecewise linear function $f$ and a locally constant function $\phi$ (outside a finite number of singularities). The relation is through an explicit ansatz \cite{Tod26b} for Hermitian instantons in terms of two axisymmetric harmonic functions $(U,\Phi)$ on $\mathbb{R}^3$. The functions $U$ and $\Phi$ are singular on the axis of symmetry: denote the distance to the axis by $\rho$ and the coordinate on the axis by $z$, then $(f,\phi)$ are related to $(U,\Phi)$ by the relations
\begin{equation}
  \label{eq:2}
  \Delta U = -4\pi f(z) \delta_{\rho=0} , \qquad \Delta \Phi = -2\pi \phi(z) \delta_{\rho=0},
\end{equation}
where $\delta_{\rho=0}$ is the current of integration on the axis.

In our classification of toric Hermitian gravitational instantons in \cite{BiqGau23}, only a finite number of families of gravitational instantons exist. In sharp contrast it is easy to construct Einstein-Maxwell instantons from theorem \ref{thA}, see the examples in sections \ref{sec:classical-examples} and \ref{sec:polyt-gener-an}. In particular there are plenty of AF$_0$ instantons in the terminology of \cite{LiSun25}, that is instantons for which the metric is globally asymptotic to $\mathbb{R}^3\times S^1$, more precisely:
\begin{mcor}
  1) There is a family of AF$_0$ Einstein-Maxwell instantons on the manifold $\mathbb{R}^2\times S^2$, parameterized by $\mathbb{N}\times\mathbb{R}_+^*$. 

  2) All the blowups $(\mathbb{R}^2\times S^2) \sharp k \mathbb{C}P^2$ for $k\geq0$ carry AF$_0$ Einstein-Maxwell instantons.
\end{mcor}
In particular no uniqueness for AF$_0$ Einstein-Maxwell instantons can be expected, contrarily to the case of gravitational instantons: the Riemannian black hole uniqueness conjecture in \cite[conjecture 8.1]{LiSun25} proposes that the only AF$_0$ gravitational instanton should be the Schwarzschild metric.

The article is organized in the following way. In section \ref{sec:lebrun-tod-ansatz} we recall what we need from the LeBrun-Tod ansatz, which gives toric Hermitian Einstein-Maxwell metrics in terms of two axisymmetric harmonic functions $U$ and $\Phi$ on $\mathbb{R}^3$. With the help of Kähler toric geometry we determine $U$ and $\Phi$ globally in section \ref{sec:behav-near-bound} in terms of functions $f(z)$ and $\phi(z)$ on $\mathbb{R}$, which enables us to perform the inverse construction (section \ref{sec:construction}) to obtain a metric on the locus where the torus action is free. We study the conditions to compactify the metric into a complete ALF metric in section \ref{sec:behav-at-bound}. In some cases the metric turns out to be Ricci flat and this is analyzed in section \ref{sec:ricci-flat-case}. We prove the definitive correspondence between Einstein-Maxwell instantons and certain pairs $(f,\phi)$ in section \ref{sec:the-algorithm}, and with polytopes in section \ref{sec:polytope}, thus proving theorem \ref{thA}. The examples with two or three singular points are completely worked out in section \ref{sec:classical-examples}, and general methods to generate polytopes are given in section \ref{sec:polyt-gener-an}.

\subsubsection*{Acknowledgements}
The authors thank Claude LeBrun and Paul Tod for discussions and encouragements about Einstein-Maxwell equations.

The first author is supported by a chair of the Institut Universitaire de France.

AI was used for final checks and improvements to the paper.

\section{The LeBrun-Tod ansatz}
\label{sec:lebrun-tod-ansatz}

We consider Hermitian Einstein-Maxwell metrics $(M^4,g)$, by which we mean Einstein-Maxwell metrics such that both the metric and the Ricci tensor are invariant under a complex structure (this is called `strongly Hermitian' in \cite{LeB15}). For a non Kähler metric, this is equivalent \cite[Theorem A]{LeB15} to the following conditions:
\begin{enumerate}
\item in the conformal class of $g$ there is a Kähler metric $g_K=x_1^2 g$, where $x_1$ is a positive function on $M$, in particular $M$ is also a complex manifold for a complex structure $J$;
\item the function $x_1$ on $(M,g_K)$ is the potential of a holomorphic vector field, that is the Hamiltonian vector field $T:=J \nabla^{g_K} x_1$ is a Killing vector field of $g_K$ (and of $g$ as well);
\item the scalar curvature of $g$ is zero (in general it can be a constant for Einstein-Maxwell metrics but here we only consider instantons).
\end{enumerate}
If $g_K=x_1^2g$ one has the formulas
\begin{align}
  \label{eq:3}
  \Ric_0^g &= \Ric_0^{g_K} + \frac1{x_1} (\nabla^{g_K}dx_1)_0, \\
  \Scal^g &= x_1^2 \Scal^{g_K} - 6x_1 \Delta^{g_K}x_1 - 12 |dx_1|_{g_K}^2. \label{eq:4}
\end{align}

We now recall briefly the ansatz of Tod \cite{Tod26b}, which gives an explicit local formula for toric Hermitian Einstein-Maxwell instantons: indeed in the rest of the paper we will need both the final formulas and their derivation.

\subsection{The LeBrun ansatz}
If a Kähler manifold $(M^4,g_K)$ admits a Hamiltonian Killing vector field $T$, then one can write locally $g_K$ and its Kähler form $\omega_K$ via the LeBrun ansatz \cite{LeB91b}:
\begin{align}\label{eq:5}
  g_K &= W(dx_1^2+e^v(dx_2^2+dx_3^2))+W^{-1}\eta^2, \\
  \omega_K &= dx_1\wedge\eta+We^vdx_2\wedge dx_3.\label{eq:6}
\end{align}
The $x_i$ are functions: $x_1$ is a moment of the Hamiltonian vector field $T$, and $(x_2,x_3)$ can be determined from the choice of a $T$-invariant holomorphic 2-form $\Omega$ satisfying $|\Omega|^2=4e^{-v }$ by $d(x_2+ix_3)=-T\lrcorner \Omega$. Finally the 1-form $\eta$ satisfies $T\lrcorner\eta=1$ and
\begin{equation}
  \label{eq:7}
  d\eta=(We^v)_{x_1}dx_2\wedge dx_3+W_{x_2}dx_3\wedge dx_1+W_{x_3}dx_1\wedge dx_2.
\end{equation}
The scalar curvature and the compatibility equation for $d\eta$ are
\begin{align}
  \label{eq:8}
  (e^v)_{x_1x_1}+v_{x_2x_2}+v_{x_3x_3} &= - W e^v \Scal^{g_K}, \\
  (We^v)_{x_1x_1}+W_{x_2x_2}+W_{x_3x_3}&=0.\label{eq:9}
\end{align}

\subsection{The Einstein-Maxwell equation}
Now consider the conformal metric $g=x_1^{-2}g_K$. Our Einstein-Maxwell equation is $\Scal^g=0$. We calculate $d^Cx_1=W^{-1}\eta$ and therefore $\Delta^{g_K}x_1=-\Lambda dd^Cx_1=-W^{-1}v_{x_1}$. From (\ref{eq:4}) the equation $\Scal^g=0$ becomes
\begin{equation}
  \label{eq:10}
  \Scal^{g_K} = 6x_1 \frac{W_0}W, \qquad W_0 = \frac2{x_1^3}-\frac{v_{x_1}}{x_1^2},
\end{equation}
In the Ricci flat case $W_0=kW$ and $\Scal^{g_K}=6kx_1$ for some constant $k>0$, see \cite[Proposition 3.3]{BiqGau23}.

Together equations (\ref{eq:8}) and (\ref{eq:10}) give
\begin{equation}
  \label{eq:11}
  (e^v)_{x_1x_1}+v_{x_2x_2}+v_{x_3x_3} = -12x_1^{-2}e^v+6x_1^{-1}(e^v)_{x_1}=- 6x_1e^vW_0.
\end{equation}

We now introduce the change of variable $\xi=x_1^{-1}$ and the functions $V=x_1^2W$ and $u=v-4\log x_1=v+4\log \xi$. Then we rewrite the metric as
\begin{equation}
  \label{eq:12}
  g=x_1^{-2}g_K=V\big(d\xi^2+e^u(dx_2^2+dx_3^2)) + V^{-1}\eta^2
\end{equation}
The system of equations (\ref{eq:9}) and (\ref{eq:11}) becomes
\begin{align}
  (e^u)_{\xi\xi}+u_{x_2x_2}+u_{x_3x_3}&=0,\label{eq:13}\\
  \big(\xi^2(\xi^{-2}e^uV)_\xi\big)_\xi+V_{x_2x_2}+V_{x_3x_3}&=0.\label{eq:14}
\end{align}
The last equation can be transformed \cite{Tod26b} into a simpler equation for the function $X=\xi^{-1}V$:
\begin{equation}
  \label{eq:15}
  (Xe^u)_{\xi\xi}+X_{x_2x_2}+X_{x_3x_3}=0.
\end{equation}
The metric depends on the two functions $u$ and $X$. In the Ricci flat situation, $W=W_0$ which fixes $X$ so the only unknown is $u$.

\subsection{Resolution in the toric case}
We now suppose that we are in the toric situation. The toric action is generated by $T$ and an additional vector field that we choose to be $\partial_{x_3}$. So the data now depends only on $(\xi,x_2)$, and our equations (\ref{eq:13}) and (\ref{eq:15}) become
\begin{align}
  \label{eq:16}
  (e^u)_{\xi\xi}+u_{x_2x_2}&=0,\\ (Xe^u)_{\xi\xi}+X_{x_2x_2}&=0.\label{eq:17}
\end{align}
From (\ref{eq:7}) the 1-form can be written under the form $\eta=dt-Fdx_3$, with $F_\xi=-V_{x_2}$ and $F_{x_2}=\xi^2(\xi^{-2}e^uV)_\xi$.

The 2-dimensional Toda equation (\ref{eq:16}) is solved by the Ward ansatz: there exists a real axisymmetric harmonic function $U(\rho,z)$ on $\mathbb{R}^3$:
\begin{equation}
  \label{eq:18}
  U_{zz}+U_{\rho\rho} + \frac{U_\rho}\rho = 0,
\end{equation}
such that the change of coordinates
\begin{equation}
  \label{eq:19}
  \xi=\frac12\rho U_\rho, \qquad x_2=-\frac12U_z
\end{equation}
gives the solution $u$ as
\begin{equation}
  \label{eq:20}
  u = 2 \log \rho.
\end{equation}
Then the second equation (\ref{eq:17}) is solved by taking $X=\Phi_\xi$ for a function $\Phi(\xi,x_2)$, such that in coordinates $(\rho,z)$ the function $\Phi(\rho,z)$ is another axisymmetric harmonic function on $\mathbb{R}^3$. Indeed the linearization of the Toda equation (\ref{eq:16}) gives
\begin{equation}
  \label{eq:21}
  (e^u\Phi_\xi)_\xi + \Phi_{x_2x_2} = 0
\end{equation}
but in terms of the coordinates $(\rho,z)$ it is the linearization of the harmonic function equation which is already linear, so equation (\ref{eq:21}) is equivalent to the harmonicity of $\Phi(\rho,z)$ on $\Bbb{R}^3$. But if $\Phi$ satisfies (\ref{eq:21}) then $X=\Phi_\xi$ satisfies (\ref{eq:17}).

So all the equations are now solved in terms of two axisymmetric harmonic functions $U$ and $\Phi$ on $\mathbb{R}^3$.  Making the calculations for the change of variables, one obtains the following:
\begin{thm}[Tod ansatz \cite{Tod26b}]\label{thm:resol-toric-case}
  Any toric Hermitian Einstein-Maxwell instanton can be written locally as
  \begin{equation}
    \label{eq:22}
    g=e^{2\nu}(d\rho^2+dz^2)+V\rho^2dx_3^2+V^{-1}(dt-Fdx_3)^2,
  \end{equation}
  where $\nu$, $V$ and $F$ are expressed in terms of two axisymmetric harmonic functions $U$ and $\Phi$ as
  \begin{align}
    \label{eq:23}
    V&=\frac{U_\rho(\Phi_zU_{z\rho}-\Phi_\rho U_{zz})}{U_{z\rho}^2+U_{zz}^2}, \\
    e^{2\nu}&=V\frac{\rho^2}4(U_{z\rho}^2+U_{zz}^2), \label{eq:24} \\
    F &= \frac{\rho U_\rho(\Phi_zU_{zz}+\Phi_\rho U_{z\rho})}{U_{z\rho}^2+U_{zz}^2}-H.\label{eq:25}
  \end{align}
  Here $H$ is a conjugate of $\Phi$, defined by $H_\rho=-\rho\Phi_z$ and $H_z=\rho\Phi_\rho$.
\end{thm}

\section{Behavior near the boundary}
\label{sec:behav-near-bound}

In this section we use the machinery of toric Kähler geometry to determine the global behavior of the functions $(U,\Phi)$ of an ALF Einstein-Maxwell instanton. The analysis done in \cite[§~4]{BiqGau23} remains valid for the function $U$ and we will apply directly these results.

Our definition of an ALF metric is the same as in \cite[Definition 1.1]{BiqGau23}, and we recall it quickly. We say that $(M^4,g)$ is ALF is it has one end diffeomorphic to $(R,\infty)\times L$, where $L$ is $S^1\times S^2$ (AF case) or a finite quotient of $S^3$, and $g$ has the asymptotic
\begin{equation}
  \label{eq:26}
  g = dr^2 + r^2\gamma + \eta^2 + h, \quad \text{ with } |\nabla^kh|=O(r^{-1-k}).
\end{equation}
Here $T$ is a vector field on $L$, which leaves invariant a 1-form $\eta$ such that $\eta(T)=1$, and $\gamma$ is a transverse metric to the action of $T$ with constant curvature $+1$ (one can extend it to the whole tangent bundle of $L$ by requesting $\ker \gamma=\langle T \rangle$). The derivative $\nabla$ is taken with respect to $dr^2 + r^2\gamma + \eta^2$. Finally, if $(M^4,g)$ is toric, we ask the action of $T$ to be induced by the action of some element of the infinitesimal torus.

In \cite[Proposition 1.6, section 2]{BiqGau23} we proved that if $g$ is ALF, not Kähler, but conformally Kähler, then, up to a multiplicative constant, the conformal factor is equivalent to $r^2$ at infinity (this proposition is written with a Ricci flat assumption which is actually not used). The Kähler metric $g_K$ has therefore the asymptotic behavior
\begin{equation}
  \label{eq:27}
  g_K \sim \frac g{r^2} \sim \frac{dr^2}{r^2} + r^2\eta^2 + \gamma .
\end{equation}
The metric $\frac{dr^2}{r^2} + r^2\eta^2$ is asymptotically a 2-dimensional cusp, so this formula is typical of a `Poincaré behavior' of $g_K$ at infinity. Note that this is in a local sense since the vector field may have non closed orbits so a priori one cannot compactify by adding a divisor.

\subsection{Toric Kähler geometry}
A good reference on the basic material on toric Kähler geometry is the lecture notes \cite{Apo22}. We have a toric Kähler manifold $(M^4,g_K)$ with a Hamiltonian action of a 2-torus $\mathbb{T}=\mathbb{R}^2/\Lambda$. We denote by $\mathbb{t}\simeq \mathbb{R}^2$ its Lie algebra. In toric Kähler geometry, we express the Kähler form as
\begin{equation}
  \label{eq:28}
  \omega_K=d\mu_1\wedge d\theta_1+d\mu_2\wedge d\theta_2,
\end{equation}
where $(\theta_1,\theta_2)$ are angle coordinates are $(\mu_1,\mu_2)$ are the corresponding action coordinates, defined by $d\mu_i=-\partial_{\theta_i}\lrcorner\omega_K$. The image of the moment map $\mu=(\mu_1,\mu_2)$ is a convex polytope $P\subset\mathbb{t}^*$. The toric action is free over the interior $\mathring P$ of $P$, the edges correspond to divisors and the vertices to fixed points of the action. There is a convex function $\psi$, called the symplectic potential, such that
\begin{equation}
  \label{eq:29}
  g_K = \sum_{i,j=1}^2 \psi_{\mu_i\mu_j}d\mu_id\mu_j + \psi^{\mu_i\mu_j}d\theta_id\theta_j,
\end{equation}
where $(\psi^{\mu_i\mu_j})$ is the inverse of the Hessian matrix $(\psi_{\mu_i\mu_j})$. One can define a holomorphic 2-form $\Omega$ over $\mathring P$ as
\begin{equation}
  \label{eq:30}
  \Omega = i(d\psi_{\mu_1}+id\theta_1)\wedge(d\psi_{\mu_2}+id\theta_2).
\end{equation}
If $M$ is smooth the form $\Omega$ extends on $M$ as a meromorphic 2-form with simple poles on the divisors.

For $M$ to be smooth the polytope $P$ must satisfy the Delzant condition: each edge must have a primitive outward normal $v_E\in\Lambda$, and for two successive edges $E$, $E'$, the normals $(v_E,v_{E'})$ must be an integral basis of $\Lambda$. In our case there will be an edge corresponding to the end of $M$ and this edge does not need to satisfy these conditions. Each edge $E$ has therefore an equation $\lambda_E$ which is an affine function on $\mathbb{t}^*$ with derivative $-v_E$ (so that $\lambda_E>0$ in $\mathring P$). The smoothness of $g_K$ is then guaranteed by the behavior of the symplectic potential on the boundary of $P$:
\begin{itemize}
\item near an edge $E$ of the polytope, one must have $\psi=\frac12 \lambda_E\log \lambda_E+$smooth function;
\item near a vertex $E\cap E'$ of the polytope, one must have $\psi=\frac12 \lambda_E\log \lambda_E+\frac12 \lambda_{E'}\log \lambda_{E'}+$smooth function.
\end{itemize}

The behavior needed at infinity was detailed in \cite[section 4.3]{BiqGau23}. There is an edge $E_\infty$ corresponding to infinity, and we take an affine equation $x_1$ of this edge (this equation needs not be integral). We also take the equation $\lambda$ of the edge $E_0$ going to infinity so that $(E_\infty,E_0)$ has positive orientation. For the metric $x_1^{-2}g_K$ to be ALF, we need $g_K$ to have `Poincaré behavior', which is seen on the symplectic potential by:
\begin{equation}
  \label{eq:31}
  \psi(x_1,\lambda) = - \log x_1 + \frac12\big(\lambda\log \lambda+(2-\lambda)\log(2-\lambda)\big) + \zeta,
\end{equation}
where $\zeta$ vanishes on $E_\infty$. and the derivatives $x_1^2\zeta_{x_1x_1}$, $x_1\zeta_{x_1\lambda}$ and $\zeta_{\lambda\lambda}$ all satisfy estimates $(x_1\partial_{x_1})^k\partial_\lambda^\ell \zeta=O(x_1)$. Note that the second term in the RHS of (\ref{eq:31}) is the symplectic potential of a metric of constant curvature $+1$, which reflects our hypothesis that the metric $\gamma$ in the development of $g$ has constant curvature $+1$.

\subsection{Boundary conditions for $U$}
We now combine toric geometry with our setting in section \ref{sec:lebrun-tod-ansatz}. The potentials of Hamiltonian holomorphic vector fields are exactly the affine functions on $P$, so we can choose $\mu_1=x_1$. Then from $T\lrcorner \Omega=-d(x_2+ix_3)$ and (\ref{eq:30}) we extract $(x_2,x_3)=(\psi_2,\theta_2)$. The variable $x_2$ is globally determined and the variable $x_3$ is an angular variable. So finally we have the action-angle coordinates $(x_1,\theta_1,\mu_2,\theta_2=x_3)$. The function $v$ is recovered by $e^{-v}=\frac14|\Omega|^2$ and $\xi=x_1^{-1}$.

The region $\rho>0$ corresponds to the free locus of the action, that is to $\mathring P$. The edge $x_1=0$ of $P$ corresponds to the end of $M$, and $\rho$ vanishes on the other edges of $P$. The function $U$ is determined by the change of variables (\ref{eq:19})--(\ref{eq:20}), so it is completely determined by the Kähler metric $g_K$ exactly as in \cite[section 4]{BiqGau23}, where only the smoothness of the Kähler metric and its behavior at infinity is used, but not the Ricci flat equations. Therefore we obtain the same conclusions:
\begin{enumerate}
\item the functions $(\rho,z)$ give a diffeomorphism from $\mathring P$ to the upper half plane;
\item one has the following asymptotics of $U$ near $\rho=0$ and at infinity: there is a continuous, piecewise linear function $f(z)$ such that
  \begin{equation}
    \label{eq:32}
    U(\rho,z) \sim
    \begin{cases}
      f(z) \log \rho^2 & \text{ when }\rho\rightarrow0, \\ U_0(\rho,z)=2r + z \log \frac{r-z}{r+z} & \text{ when } r:=\sqrt{\rho^2+z^2} \rightarrow \infty;
    \end{cases}
  \end{equation}
\item the slopes of $f(z)$ when $z\rightarrow\pm\infty$ are $\pm1$.
\end{enumerate}
The singularities of the function $f$ are at points $z_1<\cdots<z_d$, which correspond to the vertices of the polytope $P$ (except that of the edge at infinity). Note that the argument in \cite[section 4.5]{BiqGau23} for the convexity of the function $f$ (that is, the slopes of $f$ are increasing from $-1$ to $1$) relies on the formula for $g$ in terms of $U$ and therefore it does not extend here. Actually we will see that in our case convexity of $f$ is not required.

\subsection{Boundary conditions for $\Phi$}
We now analyze the function $\Phi$ in a similar way. We have $\Phi_\xi=X$ so $x_1\Phi_{x_1}=-\xi\Phi_\xi=-V=-x_1^2W$. The vector field $\partial_{x_1}$ is taken in the coordinates $(x_1=\mu_1,x_2=\psi_{\mu_2})$ so is not equal to the affine vector field $\partial_{\mu_1}$ of the coordinates $(\mu_1,\mu_2)$. An immediate calculation gives
\begin{equation}
  \label{eq:33}
  \partial_{x_1} = \partial_{\mu_1}-\frac{\psi_{\mu_1\mu_2}}{\psi_{\mu_2\mu_2}} \partial_{\mu_2}.
\end{equation}

First we analyze this near the edge at infinity $x_1=0$. The transverse metric $g_K$ is Poincaré like, that is asymptotic to $\frac{dx_1^2}{x_1^2}+x_1^2\eta^2$, so comparing with (\ref{eq:5}) it follows that $W\sim x_1^{-2}$. By (\ref{eq:31}) one has $\frac{\psi_{\mu_1\mu_2}}{\psi_{\mu_2\mu_2}}=O(x_1)$, so $x_1\Phi_{x_1}\sim -1$ and $\Phi\sim-\log x_1$. At infinity by \cite[(62)]{BiqGau23} one has $\rho\sim \frac{g(\mu_2)}{x_1}$ for some positive function $g$, so one obtains
\begin{equation}
  \label{eq:34}
  \Phi \underset{r\rightarrow\infty}\sim \log \rho.
\end{equation}

The analysis is similar near an edge which is parallel to the edge at infinity, so given by an equation $\lambda_1=a-x_1$ for some constant $a>0$. The formula for $g_K$ implies that near the edge $W\sim b/\lambda_1$ for some constant $b>0$, and therefore $\Phi_{\lambda_1}=x_1W\sim ab/\lambda_1$. It follows that $\Phi\sim ab\log \lambda_1$, with $\log \lambda_1\sim \frac12 \log \rho$ by \cite[(52)]{BiqGau23}. Finally,
\begin{equation}
  \label{eq:35}
  \Phi \underset{x_1\rightarrow a}\sim \frac{ab}2 \log \rho.
\end{equation}

Now consider another finite edge $E$: we complete an integral equation $\lambda_1$ of the edge with another affine coordinate $\lambda_2$, then $\psi=\frac12 \lambda_1 \log \lambda_1 +$smooth function, so $g_K|_P=d^2\psi=\frac{d\lambda_1^2}{2\lambda_1}+\text{ smooth}$. Therefore $\frac{\psi_{\mu_1\mu_2}}{\psi_{\mu_2\mu_2}} \sim \frac{d\lambda_1(\partial_{\mu_1})}{d\lambda_1(\partial_{\mu_2})}$ and by (\ref{eq:33}) we have $d\lambda_1(\partial_{x_1})=0$ on $E$, that is $\partial_{x_1}$ is tangent to $E$. The equation $x_1\Phi_{x_1}=-V$ gives us only that $\Phi_{x_1}$ is bounded on $E$.

To obtain the behavior of $\Phi$ near $E$, we exploit the full strength of the ansatz. Near $E$ we have $U\sim f(z)\log \rho^2$, from which it follows that $U_\rho\sim \frac{2f}\rho$, $U_{z\rho}\sim\frac{2f'}\rho$ and $U_{zz}$ is bounded, see equation (\ref{eq:46}). Observe that the slope $f'\neq0$ because $E$ is not parallel to the edge at infinity. From (\ref{eq:23}) we obtain
\begin{equation}
  \label{eq:36}
  \frac{2f'}\rho \Phi_z - U_{zz}\Phi_\rho \sim \frac{2(f')^2V}{\rho f}.
\end{equation}
The function $V$ is locally bounded on $E$, and we have just seen that the tangential derivative $\Phi_z$ is bounded, so it follows that $\Phi_\rho=O(\frac1\rho)$. Together with $\Phi_z=O(1)$, the only possibility for a harmonic function is
\begin{equation}
  \label{eq:37}
  \Phi\underset{\rho\rightarrow0}\sim \phi(z) \log \rho, \qquad \phi(z) \text{ locally constant.}
\end{equation}
The formula (\ref{eq:37}) coincides with (\ref{eq:35}) for the case of an edge which is parallel to the edge at infinity, so (\ref{eq:37}) is valid in general, except at the singular points $z_i$, but the control on $\partial_{x_1}\Phi$ implies that no additional distributional singularity of $\Phi$, concentrated at the $z_i$, is possible.

\section{The construction}
\label{sec:construction}

We can now proceed to the global construction of ALF Einstein-Maxwell instantons. The idea is to produce axisymmetric harmonic functions $(U,\Phi)$ satisfying the boundary conditions obtained in section \ref{sec:behav-near-bound}, and then to understand under which conditions the formulas of Theorem \ref{thm:resol-toric-case} give well-defined metrics, in particular we need to check that the formulas for the coefficients give positive quantities.

\subsection{The functions $U$ and $\Phi$}
\label{sec:functions-u-phi}

The function $U(\rho,z)$ satisfies the same condition as in \cite{BiqGau23} so it is produced in the same way: fix $z_1<z_2<\cdots<z_d$ and add $z_0=-\infty$ and $z_{d+1}=+\infty$. The piecewise linear function $f(z)$ has singularities at points $z_i$, has slopes $(f'_i)_{i=0,...,d}$ with $f'_0=-1$ and $f'_d=1$, and so can be written as
\begin{equation}
  \label{eq:38}
  f(z) = A + \sum_1^d a_i |z-z_i|
\end{equation}
for real numbers
\begin{equation}
  \label{eq:39}
  a_i=\frac12(f'_i-f'_{i-1})
\end{equation}
satisfying $\sum_1^d a_i=1$. The real number $A$ must be such that $f(z)>0$ for all $z$. The corresponding harmonic function is
\begin{equation}
  \label{eq:40}
  U(\rho,z) = A \log \rho^2 + \sum_1^d a_i U_0(\rho,z-z_i).
\end{equation}

The function $\Phi$ satisfies the boundary conditions (\ref{eq:34}) and (\ref{eq:37}). The only harmonic function satisfying this constraint is constructed in the following way. First denote
\begin{equation}
  \label{eq:41}
  \Phi_0(\rho,z)=-\log(r+z).
\end{equation}
This is a model for $\rho\rightarrow0$, with $\Phi\sim -2\log \rho$ when $z<0$ and $\Phi\sim O(1)$ when $z>0$. Now denote $\phi_i$ the value of $\phi(z)$ on the segment $]z_i,z_{i+1}[$ and define
\begin{equation}
  \label{eq:42}
  b_i=\frac12(\phi_i-\phi_{i-1}).
\end{equation}
Because of the behavior (\ref{eq:34}) when $r\rightarrow\infty$ one has $\phi_0=\phi_r=1$ and therefore $\sum_1^d b_i=0$; the function $\phi$ is given by the formula
\begin{equation}
  \label{eq:43}
  \phi(z) = 1 + \sum_1^d b_i \frac{z-z_i}{|z-z_i|}.
\end{equation}
Then the only possibility for $\Phi$ is
\begin{equation}
  \label{eq:44}
  \Phi(\rho,z) = \log \rho + \sum_1^d b_i \Phi_0(\rho,z-z_i).
\end{equation}
Note that the conventions for $U$ and $\Phi$ are slightly different (use of $\log \rho^2$ or $\log \rho$) but this choice will give simpler formulas.

Finally the function $H$ conjugate to $\Phi$ can be chosen to be
\begin{equation}
  \label{eq:45}
  H(\rho,z) = z + \sum_1^d b_ir_i + \mathrm{cst.}
\end{equation}
The constant is free and will be fixed in section \ref{sec:at-boundary-polytope}.

\subsection{Positivity of the coefficients of the metric}
\label{sec:posit-coeff-metr}

Given the formulas (\ref{eq:40}) and (\ref{eq:44}) we obtain an Einstein-Maxwell instanton for $\rho>0$, provided that the formulas (\ref{eq:23})--(\ref{eq:25}) give positive functions $V$ and $e^{2\nu}$; in particular we need $U_{z\rho}^2+U_{zz}^2>0$. Denoting by $r_i$ the distance to the point $(z_i,0)$, we obtain
\begin{equation}
  \label{eq:46}
  U_\rho = \frac2\rho (A + \sum_1^d a_ir_i), \quad U_{zz}=-2\sum_1^d \frac{a_i}{r_i}, \quad U_{z\rho}=\frac2\rho \sum_1^d a_i \frac{z-z_i}{r_i}.
\end{equation}

\begin{lem}
  If the sequence $(f'_i)$ changes sign only once, then the function $U_{z\rho}^2+U_{zz}^2$ is positive for all $(z,\rho)$ such that $\rho>0$.

  If every $f'_i\neq0$, then the converse is true. It remains true if some $f'_j=0$ and $\sum\frac{a_i}{|z-z_i|}>0$ for $z_j<z<z_{j+1}$.
\end{lem}
In the sequel, in order to have $U_{z\rho}^2+U_{zz}^2>0$, we will suppose that the $(f'_i)$ changes sign only once. The only case where we have not established that it is necessary is when a slope $f'_j$ vanishes, but this case will follow from the interpretation of $f'_j$ in terms of the polytope, see proposition \ref{prop:Ptoslopes}.
\begin{proof}
  Observe that when $r\rightarrow\infty$ one has (with $\bar z=\sum a_iz_i$):
  \begin{equation}
    \label{eq:47}
    U_{z\rho} \sim \frac{2(z-\bar z)}{r\rho}, \quad U_{zz}\sim-\frac2r,
  \end{equation}
and when $\rho\rightarrow0$ one has
  \begin{equation}
    \label{eq:48}
    U_{z\rho} \sim \frac{2f'(z)}\rho, \quad U_{zz} \sim -2 \sum \frac{a_i}{|z-z_i|}.
  \end{equation}
  So under the hypothesis of the lemma, we have $U_{z\rho}^2+U_{zz}^2>0$ when $r\rightarrow\infty$, and also near the axis $\rho=0$ (if $f'_j=0$ we need the additional hypothesis that $\sum\frac{a_i}{|z-z_i|}>0$ for $z_j<z<z_{j+1}$). Therefore we can restrict to a large compact region of the upper half-space.
  
  The vanishing locus of $U_{z\rho}^2+U_{zz}^2$ is the set of critical points of the harmonic function $U_z$. Zeros of gradients of harmonic functions in $\mathbb{R}^2$ always have negative index, and this is not changed by the additional term in the equation (\ref{eq:18}) for axisymmetric harmonic functions in $\mathbb{R}^3$. Therefore $U_{z\rho}^2+U_{zz}^2>0$ if and only if the degree of the gradient map $(U_{z\rho},U_{zz})$ on a large contour is zero, which we will now check. Define a large contour delimited by a half circle $r=\epsilon^{-1}$ near infinity, and by the axis $\rho=0$, except near the singular points $z_i$ when we take a small half circle $r_i=\epsilon$. We can write the formulas (\ref{eq:46}) for $U_{z\rho}$ and $U_{zz}$ in the following way: define the unit vectors
\begin{equation}
  \label{eq:49}
  v_j=(x_j,y_j):=(\frac{z-z_j}{r_j},\frac\rho{r_j}) ,
\end{equation}
then the degree we want to calculate is that of the map $v=\sum a_jv_j$. In complex notation we have $v_j=x_j+iy_j=e^{i\theta_j}$, where $\theta_j$ is the angle calculated from the point $(z_j,0)$. At infinity we have $v\sim e^{i\theta}$; on the axis $v$ is constant on each segment $(z_j,z_{j+1})$, and on each small half circle around a $z_j$ it behaves like $a_je^{i\theta_j}+\mathrm{cst.}$. Therefore the values of $v$ on each segment $(z_j,z_{j+1})$ are exactly $f'_0$, ..., $f'_d$. It is now easy to see that the half circle around $z_j$ contributes to the degree of $v$ only if there is a sign change between $f'_{j-1}$ and $f'_j$, and the contribution is by $-1$; the contribution from infinity is $+1$ and therefore we find that the degree is $1$ minus the number of sign changes.
  
The previous argument supposes that no $f'_j$ vanishes. We let the reader adapt it in the case some $f'_j=0$.

Finally, observe that if some $f'_j=0$ but the sequence $(f'_i)$ changes sign only once, then for $z\in(z_j,z_{j+1})$ we can write
\begin{align*}
  \sum_1^d \frac{a_i}{|z-z_i|} &= \frac12 \sum_0^d f'_i\big( \frac1{|z-z_i|}-\frac1{|z-z_{i+1}|} \big) \\
  &= \frac12 \sum_0^{j-1} f'_i \big( \frac1{z-z_i} - \frac1{z-z_{i+1}} \big) - \frac12 \sum_{j+1}^d f'_i \big( \frac1{z-z_i} - \frac1{z-z_{i+1}} \big).
\end{align*}
Since there is only one sign change, we have $f'_i<0$ for $i<j$ and $f'_i>0$ for $i>j$, so it follows that $\sum_1^d \frac{a_i}{|z-z_i|}>0$, which is sufficient to deduce that $U_{z\rho}^2+U_{\rho\rho}^2>0$.
\end{proof}

We now pass to the other coefficients of the metric. Observe that $U_\rho\sim \frac{2r}{\rho}$ at infinity, and $U_\rho\sim \frac{2f(z)}\rho$ when $\rho\rightarrow 0$. Since $\Upsilon=U_\rho$ satisfies the equation
\begin{equation}
  \label{eq:50}
  \Upsilon_{\rho\rho}+\frac{\Upsilon_\rho}\rho+\Upsilon_{zz}-\frac\Upsilon{\rho^2}=0,
\end{equation}
the strong maximum principle implies immediately that $U_\rho=\Upsilon>0$ everywhere. So there only remains to check the positivity of $\Phi_zU_{z\rho}-\Phi_\rho U_{zz}$. We have
\begin{equation}
  \label{eq:51}
  \Phi_z = - \sum_1^d \frac{b_i}{r_i}, \quad \Phi_\rho = \frac1\rho\big(1+\sum_1^d b_i\frac{z-z_i}{r_i}\big).
\end{equation}
Therefore the function $\rho(\Phi_zU_{z\rho}-\Phi_\rho U_{zz})$ extends continuously over the axis $\rho=0$ except at the singular points $z_i$, and we will actually need positivity including along the axis $\rho=0$. On $\rho=0$, the condition $\rho(\Phi_zU_{z\rho}-\Phi_\rho U_{zz})>0$ is
\begin{equation}
  \label{eq:52}
  \phi(z) \sum_1^d \frac{a_i}{|z-z_i|}  > f'(z) \sum_1^d \frac{b_i}{|z-z_i|}.
\end{equation}
In particular, when $z\rightarrow z_i$, this implies the two conditions
\begin{equation}
  \label{eq:53}
  \phi_{i-1} a_i \geq f'_{i-1} b_i, \quad \phi_i a_i \geq f'_i b_i.
\end{equation}
Using (\ref{eq:39}) and (\ref{eq:42}) both equations give the inequality
\begin{equation}
  \label{eq:54}
  f'_i \phi_{i-1} \geq f'_{i-1} \phi_i.
\end{equation}
We shall see in sections \ref{sec:at-boundary-polytope}--\ref{sec:at-vertex-polytope} that actually one has always the strict inequality. This will also be a sufficient condition, as the following lemma shows:
\begin{lem}
  If for any $i=1...d$ one has the inequality
  \begin{equation}
    \label{eq:55}
    f'_i \phi_{i-1}>f'_{i-1} \phi_i,
  \end{equation}
  then $\rho(\Phi_zU_{z\rho}-\Phi_\rho U_{zz})>0$, including at $\rho=0$ outside the singular points $z_i$.
\end{lem}
\begin{proof}
  First we establish some consequences of the hypothesis (\ref{eq:55}). Denote by $f'_j$ the first nonnegative slope ($f'_i<0$ for $i<j$ and $f'_i>f'_j\geq0$ for $i>j$). From $\phi_0=1$ and $-f'_{i-1}\phi_i>-f'_i\phi_{i-1}$ we deduce for all $i\leq j$ that $\phi_i>0$. Similarly, from $\phi_d=1$ and (\ref{eq:55}) we deduce by downward induction that $\phi_i>0$ for $i>j$. So finally
  \begin{equation}
    \label{eq:56}
    \phi_i>0 \quad\text{ for all }i.
  \end{equation}
  It then follows from (\ref{eq:55}) that
  \begin{equation}
    \label{eq:57}
    \phi_i f'_j > \phi_j f'_i \quad\text{ for any } i<j.
  \end{equation}

  We now pass to the proof of the inequality. Use again the unit vectors $v_i=(x_i,y_i)$ defined by (\ref{eq:49}). Extend the definition of $a_i$, $b_i$ and $v_i$ to $i=0$ by taking $a_0=0$, $b_0=1$ and $v_0=(x_0,y_0)=(1,0)$, and also set $v_{d+1}=(-1,0)$. The condition $\Phi_zU_{z\rho}-\Phi_\rho U_{zz}>0$  is then rewritten as
  \begin{equation}
    \label{eq:58}
    \big( \sum_0^d b_ix_i \big) \big( \sum_0^d a_iy_i \big) >
    \big( \sum_0^d b_iy_i \big) \big( \sum_0^d a_ix_i \big).
  \end{equation}
  We develop this as
  \begin{equation}
    \label{eq:59}
    \sum_{0\leq i,j\leq d} x_iy_j (b_ia_j-b_ja_i) > 0.
  \end{equation}
  Observe that $b_ia_j-b_ja_i=\frac14(A_{ij}+A_{i-1,j-1}-A_{i,j-1}-A_{i-1,j})$, where $A_{ij}=\phi_if'_j-\phi_jf'_i$ (so $A_{ij}>0$ if $i<j$). So we rewrite
  \begin{equation}
    \label{eq:60}
    \sum_{0\leq i,j\leq d} x_iy_j (b_ia_j-b_ja_i) = \sum_{0\leq i<j\leq d} A_{ij}(X_{ij}+X_{i+1,j+1}-X_{i,j+1}-X_{i+1,j}), 
  \end{equation}
where $X_{ij} = x_iy_j-x_jy_i$.  We need to prove that for $i<j$ the coefficients
  \begin{equation}
    \label{eq:61}
    X_{ij}+X_{i+1,j+1}-X_{i,j+1}-X_{i+1,j}=\det(v_{i+1}-v_i,v_{j+1}-v_j)
  \end{equation}
  are positive: here we need to suppose that $\rho>0$. Since the $z_i$ are increasing, it is obvious that the arguments of the unit vectors $v_i$ are increasing in the interval $[0,\pi]$; it follows easily that $\det(v_{i+1}-v_i,v_{j+1}-v_j)>0$ for $i<j$.

  In the case $\rho=0$, with our choices we just get $0$ everywhere, but this is because we added a factor $\rho$ by the choice of $v_i$. We consider instead $w_i=(\frac{z-z_i}{r_i},\frac1{r_i})$ and we again have to prove that for $i<j$ one has $\det(w_{i+1}-w_i,w_{j+1}-w_j)\geq0$ and not all these coefficients are zero. One calculates that this determinant is not zero only in the two following cases:
  \begin{itemize}
  \item $z_i<z<z_{i+1}$, then $\det(w_{i+1}-w_i,w_{j+1}-w_j)=2(\frac1{r_j}-\frac1{r_{j+1}})>0$ ;
    \item $z_j<z<z_{j+1}$, then $\det(w_{i+1}-w_i,w_{j+1}-w_j)=2(\frac1{r_{i+1}}-\frac1{r_i})>0$.
    \end{itemize}
    This proves the expected inequality.
  \end{proof}

\section{Behavior at the boundary of the polytope}
\label{sec:behav-at-bound}

In section \ref{sec:construction} we have seen how to reconstruct from a suitable data of $f$ and $\phi$ a well-defined metric over the half plane $\{\rho>0\}$. We now examine more precisely the behavior of the metric at infinity and when $\rho\rightarrow0$.

\subsection{At a finite edge of the polytope}
\label{sec:at-boundary-polytope}

Now suppose that we are near a segment $(z_i,z_{i+1})$ for some $i\in\{0,...,d\}$ (so the segment can be infinite).
\begin{itemize}
\item First suppose that the slope $f'_i\neq0$, then near this segment we have $U_\rho \sim 2f/\rho$, $U_{z\rho}\sim 2f'_i/\rho$, $U_{z\rho}^2+U_{zz}^2\sim U_{z\rho}^2 \sim 4(f'_i)^2/\rho^2$ and $\Phi_\rho\sim \phi_i/\rho$. It follows that
  \begin{equation}
    \label{eq:62}
    \Phi_zU_{z\rho}-\Phi_\rho U_{zz} \sim \frac1\rho\big(2f'(z)\Phi_z-\phi_iU_{zz}\big), 
  \end{equation}
  and
  \begin{equation}
    \label{eq:63}
    \begin{split}
      V &\sim \frac{f(z)}{2(f'_i)^2}\big(2f'(z)\Phi_z-\phi_iU_{zz}\big),\\
      e^{2\nu} &\sim \frac{f(z)}2 \big(2f'(z)\Phi_z-\phi_iU_{zz}\big), \\
      F &\sim \frac{f(z) \phi_i}{f'_i} - H.
    \end{split}
  \end{equation}
\item Now consider the case where $f'_i=0$. In that case $U_{z\rho}=O(\rho)$ near the segment $(z_i,z_{i+1})$, and we now get
  \begin{equation}
    \label{eq:64}
    \begin{split}
      V&\sim - \frac{2f(z) \phi_i}{\rho^2 U_{zz}}, \\
      e^{2\nu}&\sim -\frac12 f(z)\phi_iU_{zz} \\
      F&\sim \frac{2f(z)\Phi_z}{U_{zz}}-H.
    \end{split}
  \end{equation}
\end{itemize}  
All the functions in (\ref{eq:63}) and (\ref{eq:64}) extend continuously to $\rho=0$ (in the second case it is $\rho^2V$ rather than $V$ which extends). They actually extend smoothly by the explicit formulas for $U$ and $\Phi$. The formula $H_z=\rho\Phi_\rho$ implies $H_z(0,z)=\phi(z)$ and in particular $H(0,z)$ is a continuous function on $\mathbb{R}$.

On $(z_i,z_{i+1})$ we have $H_z=\phi_i$ which implies that if $f'_i\neq0$ then $F_z=0$ on $(z_i,z_{i+1})$, so $F$ takes a constant value $F_i$ on $(z_i,z_{i+1})$. In particular we obtain that the action of the vector $\partial_{x_3}+F_i\partial_t$ fixes the 2-sphere over $(z_i,z_{i+1})$ (this is just a $\mathbb{R}^2$ for an infinite edge). The transverse metric to the sphere is
\begin{equation}
  \label{eq:65}
  e^{2\nu} d\rho^2 + V \rho^2 dx_3^2 \sim V \big( (f'_i)^2 d\rho^2 + \rho^2 dx_3^2 \big).
\end{equation}
In the case where $f'_i=0$, the vector fixing the 2-sphere is $\partial_t$, and the transverse metric is
\begin{equation}
  \label{eq:66}
  e^{2\nu} d\rho^2 + V^{-1} dt^2 \sim \frac{-U_{zz}}{2f(z_i)\phi_i} \big( f(z_i)^2 \phi_i^2 d\rho^2 + \rho^2 dt^2 \big).
\end{equation}
In order for the metric to extend smoothly over this sphere, we therefore need the generator of small circles around the sphere to be
\begin{equation}
    \label{eq:67}
    v_i =
    \begin{cases}
      f'_i (\partial_{x_3} + F_i \partial_t), & f'_i\neq 0 \\ f(z_i) \phi_i \partial_t, & f'_i=0.
    \end{cases}
  \end{equation}
  
  Two successive values of $F$ are related in the following way:
\begin{lem}
  If $f'_{i-1}\neq0$ and $f'_i\neq0$, then
  \begin{equation}
    \label{eq:68}
    F_i-F_{i-1} = f(z_i) \big( \frac{\phi_i}{f'_i} - \frac{\phi_{i-1}}{f'_{i-1}} \big).
  \end{equation}
  If $f'_i=0$, then
  \begin{equation}
    \label{eq:69}
    F_{i+1}-F_{i-1} = f(z_i) \big( \frac{\phi_{i+1}}{f'_{i+1}} - \frac{\phi_{i-1}}{f'_{i-1}} \big) - (z_{i+1}-z_i) \phi_i.
  \end{equation}
\end{lem}
\begin{proof}
  This follows immediately from the third formula in (\ref{eq:63}) and the fact that $H(0,z)$ is continuous.
\end{proof}

Using the fact that $H$ and therefore $F$ is defined only up to an additive constant, we will always fix the constant so that $F_0=0$. This amounts to choose $-\partial_{x_3}$ as a normal for the first edge, corresponding to the segment $(-\infty,z_1)$.

From the lemma, one can observe that condition (\ref{eq:55}) is equivalent to having increasing slopes of the vectors $v_i$, so it is implied by the convexity of the polytope $P$. Another interpretation of the strict inequality will appear in section \ref{sec:at-vertex-polytope}.

\subsection{At a vertex of the polytope}
\label{sec:at-vertex-polytope}

We need to check the regularity at a vertex of the polytope. Again we are sketchy because the explicit formulas enable to check everything by hand. The main point is that if we have two integral equations $(\lambda_1,\lambda_2)$ of the two edges crossing at the vertex, then the Kähler metric on the polytope has behavior $g_K|_P=\frac{d\lambda_1^2}{2\lambda_1}+\frac{d\lambda_2^2}{2\lambda_2}$, see \cite[section 4.2]{BiqGau23}, with, up to some fixed constant,
\begin{equation}
  \label{eq:70}
  \rho \sim 2\sqrt{\lambda_1\lambda_2}, \quad z-z_i \sim (\lambda_1-\lambda_2).
\end{equation}
After calculation, this gives:
\begin{equation}
  \label{eq:71}
  g_K|_P \sim \frac{d\rho^2+dz^2}{r_i}.
\end{equation}
We must identify this with the behavior of the horizontal metric $e^{2\nu}(d\rho^2+dz^2)$, with $e^{2\nu}=\frac{\rho^2}4 U_\rho (\Phi_z U_{z\rho}-\Phi_\rho U_{zz})$. But one has $U_\rho\sim 2 f(z_i)/\rho$ and $\Phi_z U_{z\rho}-\Phi_\rho U_{zz} \sim \frac1{\rho r_i}(\phi_{i-1}f'_i-\phi_if'_{i-1})$, so we obtain
\begin{equation}
  \label{eq:72}
  e^{2\nu}(d\rho^2+dz^2) \sim \frac12 f(z_i) (\phi_{i-1}f'_i-\phi_if'_{i-1}) \frac{d\rho^2+dz^2}{r_i} .
  \end{equation}
  So we need, for some fixed constant $\kappa>0$,
\begin{equation}
  \label{eq:73}
  \phi_{i-1}f'_i-\phi_if'_{i-1} = \frac \kappa {f(z_i)},
\end{equation}
and in particular the LHS is positive, which is condition (\ref{eq:55}). Observe that, in view of (\ref{eq:67}) and (\ref{eq:68}), we actually have
\begin{equation}
  \label{eq:74}
  \kappa = \det_{(\partial_{x_3},\partial_t)}(v_{i-1},v_i).
\end{equation}
We also need $(v_{i-1},v_i)$ to be an integral basis of the lattice. With (\ref{eq:74}) it will be sufficient the $(v_i)$ to be integral and $(v_0,v_1)$ to be an integral basis. At the end we get the top order term of a smooth metric, and smoothness is a consequence of the fact that we have explicit formulas.

\subsection{Asymptotics of the metric}
\label{sec:asymptotics-metric}

We first consider the behavior at infinity, that is when $r\rightarrow\infty$. Then from (\ref{eq:46}) and (\ref{eq:51}) we calculate, when $r\rightarrow\infty$:
\begin{equation}
  \label{eq:75}
  V=1+O(r^{-1}), \quad e^{2\nu}=1+O(r^{-1}), \quad F = \frac{1+\cos\theta}2 F_d + O(r^{-1}),
\end{equation}
where $\theta$ is the angle from the origin in the plane $(z,\rho)$. Taking $\eta=dt-F_\infty dx_3$ we obtain
\begin{equation}
  \label{eq:76}
  g = d\rho^2 + dz^2 + \rho^2 dx_3^2 + \eta^2 + O(r^{-1}).
\end{equation}
We have not written the derivatives, but from the explicit formulas it is clear that the $k$-th derivative of the error term is $O(r^{-k-1})$. Formula (\ref{eq:76}) is an ALF behavior as defined in (\ref{eq:26}), with bounded Killing field at infinity $\partial_t$. Note that $d\eta=\frac12 F_d \sin\theta d\theta\wedge dx_3$, which is a multiple of standard volume form of $S^2$, as required in (\ref{eq:26}). Also, we made no assumption on the lattice, so $\partial_t$ can be irrational and generate non closed orbits.

\subsection{The complete metric}
\label{sec:complete-metric}

We have seen that the metric $g$ is ALF at infinity, and we have seen the conditions for $g$ (or equivalently $g_K$) to extend to a smooth metric above the boundary of the polytope $P$. Therefore we can state:
\begin{prop}
  Suppose the positive functions $f$ and $\phi$ are given as before and satisfy
  \begin{itemize}
  \item the slopes $(f'_i)$ change sign only once;
  \item $\phi_{i-1}f'_i-\phi_if'_{i-1}>0$ for $1\leq i\leq d$.
  \end{itemize}
 If there is a lattice such that each pair $(v_{i-1},v_i)_{1\leq i\leq d}$ is an integral basis of the lattice, then the metric $g$ extends to a complete ALF metric on a smoth toric manifold $M$.\qed
\end{prop}

\begin{rem}
  One can check that if one replaces $U$ and $\Phi$ by $\frac1{|a|} U(az+b,|a|\rho)$ and $\Phi(az+b,|a|\rho)$ which still satisfy the hypothesis, then the new metric is $a^2 h_a^*g$, with $h_a(z,\rho,x_3,t)=(az+b,|a|\rho,x_3,at)$, so the two metrics are homothetic. So a translation or an homothety on the variables $(z,\rho)$ changes the result of the construction only up to a multiplicative constant. The Kähler metric $g_K=x_1^2g$ remains unchanged.
\end{rem}

\section{The Ricci flat case}
\label{sec:ricci-flat-case}

Ricci flat metrics are special examples of Einstein-Maxwell metrics, and toric ones are obtained by a similar ansatz \cite{Tod26a,BiqGau23}. But the ansatz for Ricci flat metrics is not obviously a special case of that for Einstein-Maxwell metrics. The relation is given by:
\begin{prop}
  If the Einstein-Maxwell instanton associated to the data $(f,\phi)$ is Ricci flat, then for each $i\in\{1,...,d\}$ we have
  \begin{equation}
    \label{eq:77}
    \phi_{i-1} f'_i - \phi_i f'_{i-1} = \frac2A a_i f(z_i).
  \end{equation}
\end{prop}
\begin{proof}
  We have seen in equation (\ref{eq:10}) that the metric is Ricci flat if and only if $W_0=kW$ for a constant $k$, that is $kV=x_1^2W_0=\frac2{x_1}-v_{x_1}=\xi (\xi u_\xi-2)$. Using $u=2\log \rho$, $\xi=\frac12 \rho U_\rho$ and $\rho_\xi=-\frac2\rho \frac{U_{zz}}{U_{z\rho}^2+U_{zz}^2}$, we deduce that the metric is Ricci flat if and only if
  \begin{equation}
    \label{eq:78}
    kV = \frac{U_\rho}{U_{z\rho}^2+U_{zz}^2} \big( - U_\rho U_{zz} - \rho (U_{z\rho}^2+U_{zz}^2) \big).
  \end{equation}
  Comparing with (\ref{eq:23}), we find that $g$ is Ricci flat if and only if
  \begin{equation}
    \label{eq:79}
    k\big(\Phi_z U_{z\rho} - \Phi_\rho U_{zz}\big) = - U_\rho U_{zz} - \rho (U_{z\rho}^2+U_{zz}^2).
  \end{equation}
  Taking the limit when $\rho\rightarrow0$ near a segment $(z_i,z_{i+1})$ with $f'_i\neq0$ and using   (\ref{eq:63}), this equality implies on $(z_i,z_{i+1})$:
  \begin{equation}
    \label{eq:80}
    k\big(2f'_i \Phi_z - \phi_i U_{zz}\big) = -2f(z) U_{zz} - 4 (f'_i)^2.
  \end{equation}
  Now take $j\in\{i,i+1\}$: by (\ref{eq:46}) and (\ref{eq:51}), we have near $z_j$ the formulas $U_{zz}\sim-2a_j/r_j$ and $\Phi_z \sim -b_j/r_j$, so (\ref{eq:80}) implies
  \begin{equation}
    \label{eq:81}
    2f'_i b_j - 2\phi_i a_j = -\frac4k f(z_j) a_j
  \end{equation}
We need to fix the constant $k$: it has been fixed so that $\Scal^{g_K}=6kx_1$, and this is the convention of \cite{BiqGau23}, where it is proved that $k=2A$. One can also check directly this equality by verifying that $\lim_{r\rightarrow\infty}V=1$ on the formula (\ref{eq:78}), using the asymptotics (\ref{eq:32}) for $U$.

Now, replacing $a_j$ and $b_j$ in the left hand side with (\ref{eq:39}) and (\ref{eq:42}) gives exactly (\ref{eq:77}) for $z_i$ and $z_{i+1}$. If there is a segment with $f'_i=0$, we still recover (\ref{eq:77}) from the nearby segments.
\end{proof}

We do not really need to prove the converse of the proposition, since it is sufficient to give a proof of the results of \cite{BiqGau23} from our point of view. Indeed by (\ref{eq:73}) the condition in the proposition is
\begin{equation}
  \label{eq:82}
  f(z_i)^2 = \frac{\kappa A}{2a_i}.
\end{equation}
This already implies that the coefficients $a_i>0$, so $(f'_i)$ is increasing and $f$ is convex. Now suppose we have three successive nonnegative slopes: $0\leq f'_{i-1}<f'_i<f'_{i+1}$, then from (\ref{eq:82}) we have in particular $f(z_{i+1})^2/f(z_i)^2=a_i/a_{i+1}>1$. By definition of the $a_i$, this gives $f'_{i+1}+f'_{i-1}<2f'_i$. On the other hand, $f'_{i-1}+f'_{i+1}=\ell_if'_i$, so the signs imply $\ell_i\geq2$ which gives a contradiction. So only two successive slopes can be nonnegative, and similarly only two successive slopes can be non positive. Therefore there are at most three singular points. Starting from this and using again (\ref{eq:82}), one can write down all possible functions $f$ for a toric Hermitian gravitational instanton and deduce exactly the classification in \cite{BiqGau23}. The function $\phi$ is determined by (\ref{eq:77}).

To prove that in these cases the Einstein-Maxwell instanton given by $(f,\phi)$ satisfying (\ref{eq:77}) is actually Ricci flat, one can prove directly the converse of the proposition, but another possibility to avoid additional calculations is to use the existence of the Ricci flat instanton constructed from $f$ in \cite{BiqGau23}: it is also an Einstein-Maxwell instanton, so it has to be the Einstein-Maxwell instanton associated to $(f,\phi)$.

\section{The algorithm}
\label{sec:the-algorithm}

The vectors $v_i=f'_i(\partial_{x_3}+F_i\partial_t)$ satisfy the Delzant condition
\begin{equation}
  \label{eq:83}
  v_{i+1}+\varepsilon_i v_{i-1} = \ell_i v_i
\end{equation}
for some $\varepsilon_i=\pm1$ and $\ell_i\in\mathbb{Z}$. Suppose no slope $f'_{i-1}$, $f'_i$ or $f'_{i+1}$ vanishes, then  this can be rewritten as
\begin{equation}
  \label{eq:84}
  \begin{split}
    f'_{i+1} + \varepsilon_i f'_{i-1} &= \ell_i f'_i , \\
    f'_{i+1} (F_{i+1}-F_i) &=- \varepsilon_i f'_{i-1} (F_{i-1}-F_i).
  \end{split}
\end{equation}
Thanks to (\ref{eq:68}), the second equation gives
\begin{equation}
  \label{eq:85}
  (f'_{i+1}\phi_i-f'_i\phi_{i+1}) f(z_{i+1}) = \varepsilon_i (f'_i \phi_{i-1}-f'_{i-1}\phi_i) f(z_i).
\end{equation}
Since both sides are positive by (\ref{eq:55}), one must have $\varepsilon_i=1$. We can then rewrite our system as
\begin{equation}
  \label{eq:86}
  \begin{split}
    f'_{i+1}+f'_{i-1}&=\ell_i f'_i, \\ \frac{f(z_{i+1})}{f(z_i)} &= \frac{f'_i \phi_{i-1}-f'_{i-1}\phi_i}{f'_{i+1}\phi_i-f'_i\phi_{i+1}}.
  \end{split}
\end{equation}
Note that the second equation could be obtained directly as a consequence of (\ref{eq:73}). This system implies
\begin{equation}
  \label{eq:87}
  \frac{f(z_{i+1})}{f(z_i)} - 1 = f'_i \frac{\phi_{i+1}+\phi_{i-1}-\ell_i\phi_i}{f'_{i+1}\phi_i-f'_i\phi_{i+1}}.
\end{equation}
Since the LHS has the sign of $f'_i$, this implies:
\begin{prop}
  Any solution of the Einstein-Maxwell system must satisfy
  \begin{equation}
    \label{eq:88}
    \varepsilon_i>0, \qquad \phi_{i+1}+\phi_{i-1}>\ell_i\phi_i.
  \end{equation}
\end{prop}
The second condition is of course empty if $\ell_i\leq0$.
\begin{proof}
  We have proved this above in the case where $f'_{i-1}$, $f'_i$ and $f'_{i+1}$ do not vanish. Each special case where one of these three slopes is zero is obtained in the same way, as the reader can check.
\end{proof}

This leads us to our final algorithm:
\begin{thm}\label{th:algo}
  Toric ALF Einstein-Maxwell Hermitian instantons are in 1:1 correspondence with the data of
  \begin{enumerate}
  \item integers $(\ell_i)_{i=1,...,d-1}$
  \item slopes $(f'_i)_{i=0...d}$ such that $f'_0=-1$, $f'_d=1$ and the $(f'_i)$ change sign only once;
  \item positive numbers $(\phi_i)_{i=0,...,d}$ such that $\phi_0=\phi_d=1$;
  \end{enumerate}
  such that
  \begin{enumerate}
  \item for each $i\in\{1,...,d-1\}$ one has $f'_{i+1}+f'_{i-1}=\ell_i f'_i$;
  \item for each $i\in\{1,...,d\}$ one has $f'_i \phi_{i-1}>f'_{i-1} \phi_i$;
  \item for each $i\in\{1,...,d-1\}$ one has $\ell_i\phi_i < \phi_{i-1}+\phi_{i+1}$.
  \end{enumerate}
\end{thm}
In this theorem the integers $(\ell_i)$ contain the data of the topology of $M$, so given a topology, the question of existence is the question of finding the $(f'_i)$ and $(\phi_i)$ satisfying the constraints.
\begin{proof}
  We have already proved that if an Einstein-Maxwell instanton exists, then $f$ and $\phi$ satisfy these constraints. There remains to prove that if $(f'_i)$ and $(\phi_i)$ are given satisfying these conditions, then one can reconstruct the function $f$ such that the vectors $(v_i)$ defined by (\ref{eq:67}) satisfy the relations $v_{i+1}+v_{i-1}=\ell_i v_i$ for $i=1,...,d-1$.

  Given the slopes $f'_i$, the values $f(z_i)$ will determine completely the function $f$ up to translation in the variable $z$ (if $f'_i=0$ so that $f(z_i)=f(z_{i+1})$, we need instead the length $z_{i+1}-z_i$); the only fact to check is that $f(z_{i+1})-f(z_i)$ has the sign of $f'_i$.

  For simplicity we give details only in the case where the $f'_i\neq0$, the argument is easily adapted when one slope is zero. We can choose $F_0=0$. Then the value of $F_{i+1}$ is determined by its previous values by the relation $v_{i+1}+v_{i-1}=\ell_iv_i$, see the second equation in (\ref{eq:84}). Using (\ref{eq:68}) this fixes $f(z_{i+1})$, and the formula amounts to (\ref{eq:87}), which implies that $f(z_{i+1})-f(z_i)$ has the sign of $f'_i$. This now defines the singular points $z_i$ up to translation, and the piecewise linear function $f$ up to homothety. We define also the function $\phi$ with singularities at the $z_i$ and values the $\phi_i$. We now have the data $(f,\phi)$ satisfying all the conditions needed for the construction of a complete smooth Einstein-Maxwell instanton.
\end{proof}

\section{The polytope}
\label{sec:polytope}

\subsection{The moment map}
\label{sec:moment-map}

We now describe explicitly the polytopes of the Kähler metric, conformal to the Einstein-Maxwell instanton. It is sufficient to give the moments $(x_1,\mu)$ of the vector fields $(\partial_t,\partial_{x_3})$ along $\partial P$. First, since $x_1=\frac2{\rho U_\rho}$ we have $x_1|_{\partial P}=1/f(z)$. On the other hand, 
\begin{equation}
  \label{eq:89}
  d\mu = - \partial_{x_3}\lrcorner \omega_K = -F dx_1 + We^v dx_2 = - F dx_1 -\frac12 x_1^2\rho^2V dU_z.
\end{equation}
Along an edge with $f'_i\neq0$, the second term vanishes thanks to (\ref{eq:63}), and we obtain that $\mu=-\frac{F_i}{f(z)}+\mathrm{cst.}$ Along an edge with $f'_i=0$, the function $x_1$ is constant so the first term vanishes, and by (\ref{eq:64}) the second term is $\phi_i/f(z) dz$; since $f$ is constant on this edge, we get $\mu=\phi_iz/f(z_i) + \mathrm{cst.}$ So we have the value of $\mu$ up to a constant on each edge, and given (\ref{eq:68})--(\ref{eq:69}) a continuous choice is made explicit in the following proposition.
\begin{prop}\label{prop:x1-mu}
  The moments $(x_1,\mu)$ associated to the vector fields $(\partial_t,\partial_{x_3})$ are given on $\partial P$ by taking
\begin{equation}
  \label{eq:90}
  x_1|_{\partial P}=\frac1{f(z)},
\end{equation}
and, on the edge $(z_i,z_{i+1})$:
  \begin{equation}
    \label{eq:91}
    \mu|_{(z_i,z_{i+1})} =
    \begin{cases}
      - \frac{F_i}{f(z)} + \frac{\phi_i}{f'_i}, & f'_i\neq0 \\ \frac{\phi_i}{f(z_i)}(z-z_i) - \frac{F_{i-1}}{f(z_i)} + \frac{\phi_{i-1}}{f'_{i-1}}, & f'_i=0.
    \end{cases}
  \end{equation}
\end{prop}\qed

\subsection{The equations of the polytope}
\label{sec:eq-polytope}

We can now describe completely the polytope $P\subset\mathbb{t}^*$. To each $z_1,...,z_d$ corresponds a vertex $p_i$ of $P$, and we can add points $p_0$ and $p_{d+1}$ corresponding to $z=-\infty$ and $+\infty$.

\begin{prop}\label{prop:Ptophi}
  For $i=0,...,d$ the edge $[p_i,p_{i+1}]$ of the polytope $P$ is given by the equation, for $p \in\mathbb{t}^*$:
  \begin{equation}
    \label{eq:92}
    \langle v_i, p \rangle = \phi_i.
  \end{equation}
  The edge at infinity $[p_0,p_{d+1}]$ is given by the equation $\langle \partial_t,p \rangle=0$.
\end{prop}
\begin{proof}
  The vector $v_i$ is a normal to $[p_i,p_{i+1}]$, so the equation of this edge is $\langle v_i, p \rangle = \mathrm{cst}$, and we need to find the constant. Since $v_i=f'_i(\partial_{x_3}+F_i\partial_t)$, and the moments associated to $\partial_{x_3}$ and $\partial_t$ were calculated in proposition \ref{prop:x1-mu} this follows from a direct calculation: if $f'_i\neq0$,
  \begin{equation}
    \label{eq:93}
    \langle v_i, p_i \rangle = f'_i (\mu(p_i)+F_ix_1(p_i))
    = f'_i \big( -\frac{F_i}{f(z_i)} + \frac{\phi_i}{f'_i} + \frac{F_i}{f(z_i)} \big) = \phi_i;
  \end{equation}
  if $f'_i=0$, then $v_i=f(z_i)\phi_i\partial_t$ and $\langle \partial_t,p_i \rangle=x_1(p_i)=1/f(z_i)$, so the same formula remains valid.

  Since $g=x_1^{-2}g_K$, the edge at infinity is given by $x_1=0$ which is $\langle \partial_t,p \rangle=0$.
\end{proof}

\begin{prop}\label{prop:Ptoslopes}
  The slopes $f'_i$ are given in terms of the polytope $P$ by the formula
  \begin{equation}
    \label{eq:94}
    f'_i = \langle v_i,p_{d+1} \rangle.
  \end{equation}
\end{prop}
\begin{proof}
  By the previous proposition, the edge $[p_0,p_1]$ has equation $\langle v_0,p \rangle=1$. Since $v_0=-\partial_{x_3}$ this gives $\mu(p_0)=-1$. Similarly the edge $[p_d,p_{d+1}]$ has equation $\langle v_d,p \rangle=1$. Since $v_d=\partial_{x_3}+F_d\partial_t$ and $x_1(p_{d+1})=0$, this gives $\mu(p_{d+1})=1$.

From $v_i=f'_i(\partial_{x_3}+F_i\partial_t)$ this now gives $\langle v_i,p_{d+1} \rangle = f'_i\mu(p_{d+1}) = f'_i$.
\end{proof}
Suppose that some slope $f'_j=0$. By the proposition it means that $v_j$ is normal to the edge at infinity, that is the edge $E_j$ is parallel to the edge at infinity. Then by convexity of the polytope we must have $f'_i<0$ for $i<j$ and $f'_i>0$ for $i>j$, so the sequence $(f'_i)$ changes sign only once, as announced in section \ref{sec:posit-coeff-metr}.

\subsection{From the polytope to the metric}
\label{sec:from-polytope-metric}

The propositions \ref{prop:Ptophi} and \ref{prop:Ptoslopes} show that all the data $(\ell_i,f'_i,\phi_i)$ which defines the Einstein-Maxwell instanton is encoded into the polytope. We now study how to recover an Einstein-Maxwell instanton from a polytope.

Since $v_{i-1}+v_{i+1}=\ell_iv_i$, the slopes also satisfy the equation $f'_{i-1}+f'_{i+1}=\ell_if'_i$. So the $(f'_i)$ are related to the intersection matrix:
\begin{equation}
  \label{eq:95}
  C =
    \begin{pmatrix}
      -\ell_1 & 1 & 0 & 0 & 0 \\ 1 & - \ell_2 & 1 & 0 & \cdots \\ 0 & 1 & -\ell_3 & \cdots & 0 \\ \vdots & \vdots & \vdots & & \vdots \\ 0 & 0 & 0 & \cdots & -\ell_{d-1}
    \end{pmatrix},
\end{equation}
by the system
\begin{equation}
  \label{eq:96}
  C 
    \begin{pmatrix}
      f'_1 \\  \\ \vdots \\ \\ f'_{d-1}
    \end{pmatrix}
    =
    \begin{pmatrix}
      1 \\ 0 \\ \vdots \\ 0 \\ -1
    \end{pmatrix}.
  \end{equation}
In particular, if $\det C\neq0 $ then there is only one solution $(f'_i)$. The case $\det C=0$ happens if and only if $v_{d+1}=-v_0$, that is if and only if we are in the AF case. In that case, either (\ref{eq:96}) has no solution, either it has a one dimensional family of solutions determined by the value of $f'_1$. When the intersection matrix $C$ comes from a convex polytope, there always is a solution $(f'_i)$ satisfying our conditions:

\begin{thm}\label{thm:polytope-to-metric}
  Suppose that a convex polytope $P\subset\mathbb{t}^*$ is given by its vertices $p_0,...,p_{d+1}$ given with positive orientation, such that
  \begin{enumerate}
  \item for $0\leq i\leq d$ the edges $[p_i,p_{i+1}]$ have integral outward normals $v_i\in\mathbb{t}$, which satisfy the Delzant condition, that is $(v_{i-1},v_i)$ is an integral basis of the lattice for $i=1,...,d$;
  \item if $\det(v_0,v_d)\neq0$ then the edge at infinity $[p_{d+1},p_0]$ has an integral normal $v_0+v_d$. (We do not request the Delzant condition at this edge).
  \end{enumerate}
  Choose any inward pointing normal $\partial_t$ of the edge at infinity, so that $\partial_t$ gives an affine function $x_1$ which is positive in $\mathring P$ and vanishes on the edge at infinity.

  Then $P$ is the moment polytope of a Kähler metric $g_K$ on a closed manifold $M^4$, such that $x_1^{-2}g_K$ is a Hermitian ALF Einstein-Maxwell instanton.
\end{thm}
We will see examples in section \ref{sec:polyt-gener-an}.
Note that if $\det C\neq0$ the condition that $v_0+v_d$ is a normal for the edge at infinity implies that the polytope will correspond to a complex manifold which can be compactified into an orbifold by adding a divisor fixed by $v_0+v_d$, with singularities at the two fixed points at infinity.
\begin{proof}
  We first normalize the polytope with respect to translation and homotheties (which does not change the data, and changes the Kähler metric only by a multiplicative constant): we request that
  \begin{itemize}
  \item the middle of the edge at infinity $[p_0,p_{d+1}]$ is the origin, so $p_{d+1}=-p_0$;
  \item $\langle v_0,p_0\rangle=1$.
  \end{itemize}
Note that the positive sign in the second condition also gives a preferred positive orientation of the vertices $p_i$ of $P$, see the examples in section \ref{sec:classical-examples}.

If $\det(v_0,v_d)=0$ then $v_d=- v_0$, so in all cases $v_0+v_d$ is normal to the edge at infinity. In particular $\langle v_0+v_d,p_0 \rangle =0$ therefore $\langle v_d,p_{d+1} \rangle=-\langle v_d,p_0 \rangle=\langle v_0,p_0 \rangle=1$. We conclude that we have the normalization
\begin{equation}
  \label{eq:97}
  \langle v_0,p_0\rangle = \langle v_d,p_{d+1} \rangle = 1.
\end{equation}

We define the integers $(\ell_i)_{i=1,...,d-1}$ by $v_{i-1}+v_{i+1}=\ell_iv_i$. We define the $(f'_i)_{i=0,...,d}$ and the $(\phi_i)_{i=0,...,d}$ by formulas (\ref{eq:94}) and (\ref{eq:92}). It follows from (\ref{eq:97}) that
\begin{equation}
  \label{eq:98}
  f'_0=-1, \quad f'_d=\phi_0=\phi_d=1.
\end{equation}

Since $f'_i=\langle v_i,p_{d+1}\rangle=\frac12\langle v_i,p_{d+1}-p_0\rangle$, the sign of $f'_i$ says in which half space of $\mathbb{t}$ defined by the edge at infinity $p_{d+1}-p_0\in\mathbb{t}^*$ the outward normal $v_i$ sits. The convexity of the polytope then implies that $(f'_i)$ changes sign only once.

Since $0\in\partial P$ and $v_i$ is an outward normal to the edge $[p_i,p_{i+1}]$, we have for $p\in [p_i,p_{i+1}]$ the inequality $\langle v_i,p \rangle > \langle v_i,0 \rangle=0$, which gives $\phi_i>0$.

We now check that the data $((f'_i),(\phi_i))$ satisfies the conditions (1)--(3) of theorem \ref{th:algo}. Condition (1) follows directly from the definition of $f'_i$. We have $\phi_{i-1}f'_i-\phi_if'_{i-1}=\langle v_{i-1},p_i\rangle \langle v_i,p_{d+1}\rangle - \langle v_i,p_i\rangle \langle v_{i-1},p_{d+1}\rangle$ which is the determinant of the matrix of $(p_i,p_{d+1})$ is the direct basis $(v_{i-1},v_i)$. Since $0\in\partial P$ and the vertices $(p_i)$ are positively oriented, by convexity of $P$ this determinant is positive, so we have (2).

Finally, from $\phi_i=\langle v_i,p_i \rangle = \langle v_i,p_{i+1} \rangle$, evaluating $v_{i+1}+v_{i-1}=\ell_iv_i$ on $p_i$ we obtain $\ell_i\phi_i-\phi_{i-1}=\langle v_{i+1},p_i \rangle < \phi_{i+1}$ by convexity of the polytope, so we have (3).
\end{proof}

\section{Examples with two or three singular points}
\label{sec:classical-examples}

\subsection{Two singular points}
\label{sec:two-singular-points}

With two singular points, the data in theorem \ref{th:algo} is the slope $p=f'_1$, the value $\phi_1$ and the integer $\ell_1$. These must satisfy the conditions (1)--(3) which give respectively
\begin{equation}
  \label{eq:99}
  \ell_1p=0, \quad \phi_1>|p|, \quad\ell_1\phi_1 < 2.
\end{equation}

\subsubsection{Nonzero slope}
\label{sec:nonzero-slope}

We begin by the case $p\neq0$. Then (\ref{eq:99}) gives $\ell_1=0$ and $\phi_1>|p|$. From $\ell_1=0$ one has $v_2=-v_0$ so the metric is AF. We can make all the data explicit: from (\ref{eq:68}) and (\ref{eq:87}) one obtains
\begin{equation}
  \label{eq:100}
  F_1 = f(z_1) (\frac{\phi_1}p+1), \quad   f(z_2) = \frac{\phi_1+p}{\phi_1-p} f(z_1),
\end{equation}
so the whole data depends only on the value of $f(z_1)$ which can be fixed arbitrarily.

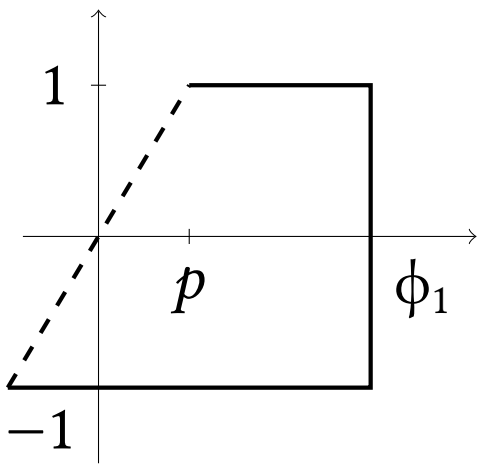
\begin{figure}[h]
      \centering
      \begin{tikzpicture}
        \draw[very thin,->] (-0.5,0) -- (2.5,0) ;
        \draw[very thin,->] (0,-1.5) -- (0,1.5) ; 
        \draw[very thin] (0.6,-0.05) node[below]{$p$} -- (0.6,0.05);
        \draw (0,-1) node[below left]{$-1$};
        \draw[very thin](-0.05,1) node[left]{$1$} -- (0.05,1);
        \draw[dashed, thick] (-0.6,-1) -- (0.6,1);
        \draw[thick] (0.6,1) -- (1.8,1) --  node[below right]{$\phi_1$} (1.8,-1) -- (-0.6,-1);
      \end{tikzpicture}
      \caption{Kerr-Newman polytopes}
      \label{fig:Kerr-Newman}
    \end{figure}

To draw the polytope we choose as in \cite{BiqGau23} the coordinates $p(\mu+F_1x_1)$ (moment of $v_1$) and $\mu$ (moment of $-v_0$). From (\ref{eq:90})--(\ref{eq:91}) we see that the points of the polytope corresponding to $z_0=-\infty$, $z_1$, $z_2$ and $z_3=\infty$ are $(-p,-1)$, $(\phi_1,-1)$, $(\phi_1,1)$ and $(p,1)$. This gives figure \ref{fig:Kerr-Newman}.
    The dashed segment corresponds to the edge at infinity, so to the infinity of the Kähler metric (which has Poincaré behavior near this edge). These metrics are the Kerr-Newman family \cite[section 4]{Tod26b}. Inside the family, one specific metric, the Kerr metric, is Ricci flat: it corresponds to $|p|<1$ and $\phi_1=1+\sqrt{1-p^2}$, as can be checked from condition (\ref{eq:77}). This also coincides with the polytope found in \cite{BiqGau23}, see figure 4.

 The constraint $\phi_1>|p|$ says that there exists a solution for exactly each polytope of this form (keeping the edges parallel), which means that this family of Einstein-Maxwell metrics is exactly parameterized by all possible values of the Kähler class (this has to be taken in a generalized sense here, since the parameter is actually the integral of the Kähler form over the divisor over the edge $E_0$ which goes to infinity, so this is a $\mathbb{C}$ which does not contribute to the homology of $M$).

We can detail more the end of an AF instanton by saying that a metric has an AF$_\alpha$ end (terminology from \cite{LiSun25}) if it is asymptotic to the quotient $(\mathbb{R}^3\times\mathbb{R})/\mathbb{Z}$, where $1\in\mathbb{Z}$ acts by a rotation of angle $2\pi\alpha$ on the first factor and a translation by $1$ on the second factor. Since our normal to the edge at infinity is $(1,f'_1)$, we have $\alpha=f'_1$, in particular $f'_1=0$ (see below) corresponds to the AF$_0$ case.

An interesting point compared to \cite{BiqGau23} is that we have no more a constraint $|f'_1|<1$, actually all values of $p=f'_1$ are possible and correspond to different metrics. In particular, if $p\in\mathbb{Z}$, the polygon (including the edge at infinity) is a regular Delzant polygon, and the corresponding Einstein-Maxwell instanton is AF$_0$. So we already have an infinite number of AF$_0$ Einstein-Maxwell instantons with the topology of $\mathbb{R}^2\times S^2$, indexed by $(p\in \mathbb{N}, \phi_1>p)$. We restricted to $p\geq0$ because there is an obvious symmetry between $p$ and $-p$; the case $p=0$ comes from section \ref{sec:zero-slope}.

Finally, by blowup (see section \ref{sec:blow-ups}) one obtains many more AF$_0$ examples of Einstein-Maxwell instantons with various topologies.

\subsubsection{Zero slope}
\label{sec:zero-slope}

If $p=0$, then $\ell_1$ is now free. The case $\ell_1=0$ is just an extension of the previous Kerr-Newman family when $p\rightarrow0$: we now have $v_1=f(z_1)\phi_1\partial_t$ and equation (\ref{eq:69}) gives us $z_2-z_1=\frac{2f(z_1)}{\phi_1}$, so again all the data is determined by the choice of $f(z_1)$, as it should. The result is the Reissner-Nordström family, with the Ricci flat metric being the Schwarzschild metric, whose polytope is a square.

The case $\ell_1\neq0$ gives other solutions. Then $v_2=-v_0+\ell_1v_1$, so $F_2=\ell_1f(z_1)\phi_1$, but equation (\ref{eq:69}) gives $F_2=2f(z_1)-(z_2-z_1)\phi_1$, and we extract
\begin{equation}
  \label{eq:101}
  \phi_1 = \frac2{\ell_1 + \frac{z_2-z_1}{f(z_1)}}.
\end{equation}
Observe that $\frac{z_2-z_1}{f(z_1)}$ is independent of homotheties so is well-defined. Formula (\ref{eq:101}) makes explicit how we established the inequality $\ell_1\phi_1<2$ of (\ref{eq:99}), which gives a constraint when $\ell_1>0$.

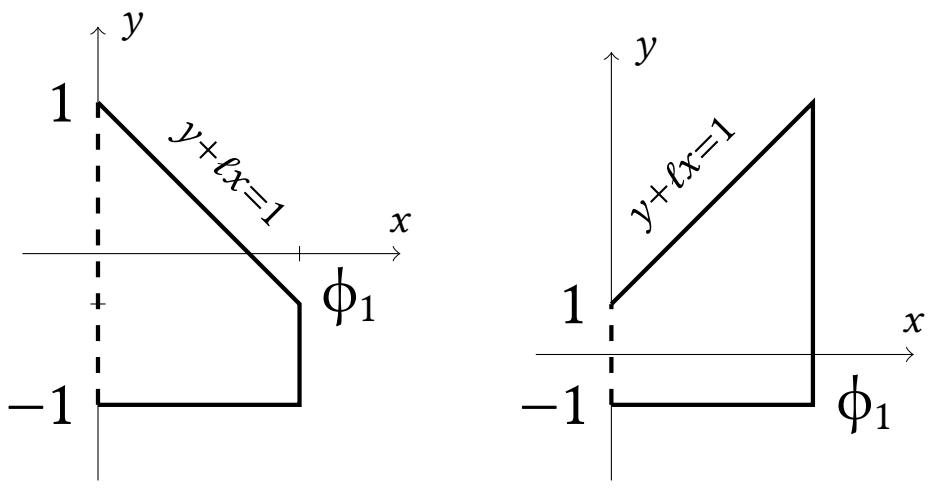
\begin{figure}[h]
      \centering
      \begin{tikzpicture}
        \draw[very thin,->] (-0.5,0) -- (2,0) node[above]{$\scriptstyle x$};
        \draw[very thin,->] (0,
        1) node[left]{$1$} -- (0,1.5) node[right]{$\scriptstyle y$};
        \draw[very thin] (0,-1.5) -- (0,-1) node[left]{$-1$};
        \draw[very thin] (1.333,-0.05) -- (1.333,0.05) node[below right]{$\phi_1$}  ;
        \draw[very thin] (-0.05,-0.333) -- (0.05,-0.333);
        \draw[thick,dashed] (0,-1) -- (0,1);
        \draw[thick] (0,-1) -- (1.333,-1) -- (1.333,-0.333) -- node[above,sloped]{$\scriptstyle y+\ell x=1$} (0,1);
      \end{tikzpicture}
      \ \ \ 
      \begin{tikzpicture}
        \draw[very thin,->] (-0.5,0) -- (2,0) node[above]{$\scriptstyle x$};
        \draw[very thin,->] (0,0.333) -- (0,2) node[right]{$\scriptstyle y$};
        \draw[very thin] (0,-0.833) -- (0,-0.333) node[left]{$-1$};
        \draw[thick,dashed] (0,-0.333) -- (0,0.333);
        \draw[thick] (0,-0.333) -- (1.333,-0.333) node[right]{$\phi_1$} --(1.333,1.666) -- node[above,sloped]{$\scriptstyle y+\ell x=1$}  (0,0.333) node[left]{$1$};
      \end{tikzpicture}
      \caption{Brill-Taub-bolt polytopes : $\ell>0$ ($\phi_1<\frac2\ell$) and $\ell<0$}
      \label{fig:polytopesBTb}
    \end{figure}

We obtain the family of `Brill-Taub-bolt' metrics (see \cite{Bri64} at least for the case $\ell=1$) which are generalizations of the Taub-bolt metric. The constraint on $\phi_1$ is exactly what we need to obtain all possible forms of the polygons (see figure~\ref{fig:polytopesBTb}), so the solutions are parameterized by all possible Kähler classes. Topologically the solutions are defined on the total space of the bundle $\mathcal{O}(\ell)$ over $S^2$, but the families contain a Ricci flat metric (the Taub-bolt metric with the two possible orientations) only for $\ell=\pm1$ , determined by $\phi_1=4/3$ for $\ell=1$ and $\phi_1=4$ for $\ell=-1$; the other values of $\ell$ give examples of families without Ricci flat metric. It looks likely, but we have not checked, that all these metrics are Hermitian for both orientations, as is the Taub-bolt metric; then the two signs $\pm\ell$ would just give different parameterizations, with respect to the two orientations, of the same family of Einstein-Maxwell instantons.

\subsection{Three singular points}
\label{sec:three-sing-points}

The data is now $(\ell_1,\ell_2)$, $(f'_1,f'_2)$ and $\phi_1>0$, $\phi_2>0$. The first condition in theorem \ref{th:algo} gives the system:
\begin{equation}
  \label{eq:102}
  \ell_1 f'_1 - f'_2 = -1, \qquad f'_1 - \ell_2 f'_2 = -1.
\end{equation}
So there are two cases:
\begin{enumerate}
\item $(\ell_1,\ell_2)=(1,1)$ and $f'_2=1+f'_1$;
\item $\ell_1\ell_2-1\neq0$, then $f'_1=\frac{-\ell_2+1}{\ell_1\ell_2-1}$ and $f'_2=\frac{\ell_1-1}{\ell_1\ell_2-1}$.
\end{enumerate}

\subsubsection{AF case: $\ell_1=\ell_2=1$}
\label{sec:case-ell_1=ell_2=1}

We have $v_0+v_2=v_1$ and $v_1+v_3=v_2$, which implies $v_3=-v_0$ so these metrics are AF. The condition that $(f'_i)$ change sign only one imply that either $f'_1<0$ either $f'_1\geq0$ and $f'_2>0$, which is always true since $f'_2=1+f'_1$. The other conditions in theorem \ref{th:algo} can be written:
\begin{equation}
  \label{eq:103}
  \phi_1>-f'_1, \quad \phi_2>f'_2, \quad \phi_1f'_2>\phi_2f'_1, \quad |\phi_1-\phi_2|<1.
\end{equation}
Observe that the third condition is empty if $f'_2>0\geq f'_1$ that is when $-1<f'_1\leq0$.

It is natural to fix $f'_1$ which fixes the asymptotic of the AF metric. Then we have a 2-dimensional family parameterized by $(\phi_1,\phi_2)$. When $-1<f'_1<0$ this family is a deformation of the Chen-Teo instantons, as recently constructed in \cite{AraDun25} by explicit formulas: for each $f'_1$ there is exactly one Ricci flat metric (see \cite{CheTeo11,BiqGau23}), and the Einstein-Maxwell instantons are a 2-dimensional family of deformations. The parameters are best understood through the moment polytope, since again they correspond exactly to taking all possible forms of the polytope with given normals, that is to taking all possible values of the Kähler class: here, because we are in the AF case, this is to take in the same generalized sense as in section \ref{sec:nonzero-slope}, that is what is fixed is the integral of the Kähler class over the divisors corresponding to the edges $E_0$ and $E_1$.

If we fix $f'_1$ outside the interval $(-1,0)$, then with the corresponding fixed asymptotics we get a family which does not contain a Ricci flat metric.

\begin{figure}[h]
    \centering
    \begin{tikzpicture}
      \draw[very thin,->] (-1,0) -- (2.5,0) node[below]{$\scriptstyle x$};
      \draw[very thin,->] (0,-1.5) -- (0,1.5) node[right]{$\scriptstyle \mu$};
      \draw[very thin] (-0.3,-0.05) -- node[below]{$f'_1$}  (-0.3,0.05) ;
      \draw[very thin] (2,-0.05) -- node[above]{$\phi_1$} (2,0.05) ;
      \draw[very thin] (0.6,-0.05) -- node[below,xshift=0.3cm]{$\phi_2-1$} (0.6,0.05) ;
      \draw[very thin] (-0.05,-1) -- node[left]{$-1$} (0.05,-1);
      \draw[thick] (0.3,-1) -- (2,-1) -- (2,-0.4) -- (0.6,1) -- (-0.3,1) node[left]{$1$};
      \draw[thick,dashed] (-0.3,1) -- (0.3,-1) ;
    \end{tikzpicture}
    \caption{AF Einstein-Maxwell instantons with three singular points}
    \label{PolytopesCT}
  \end{figure}
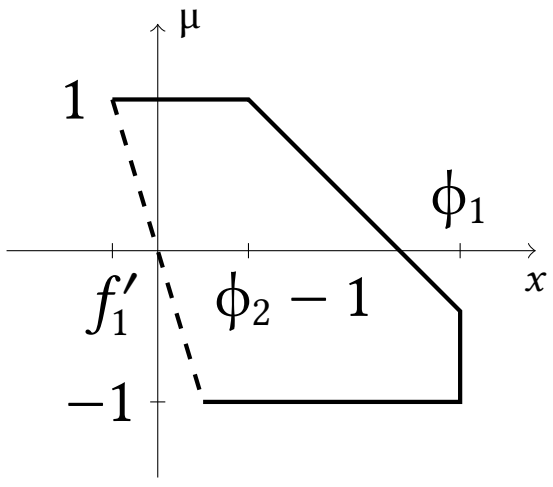

Calculating again with the coordinates $x=f'_1(\mu+F_1x_1)$ and $\mu$ we obtain the coordinates of the vertices: $(-f'_1,-1)$, $(\phi_1,-1)$, $(\phi_1,\phi_2-\phi_1)$, $(\phi_2-1,1)$ and $(f'_1,1)$, which gives figure \ref{PolytopesCT}.

\subsubsection{ALF case: $\ell_1\ell_2\neq1$}
\label{sec:case-ell_1ell_2neq1}

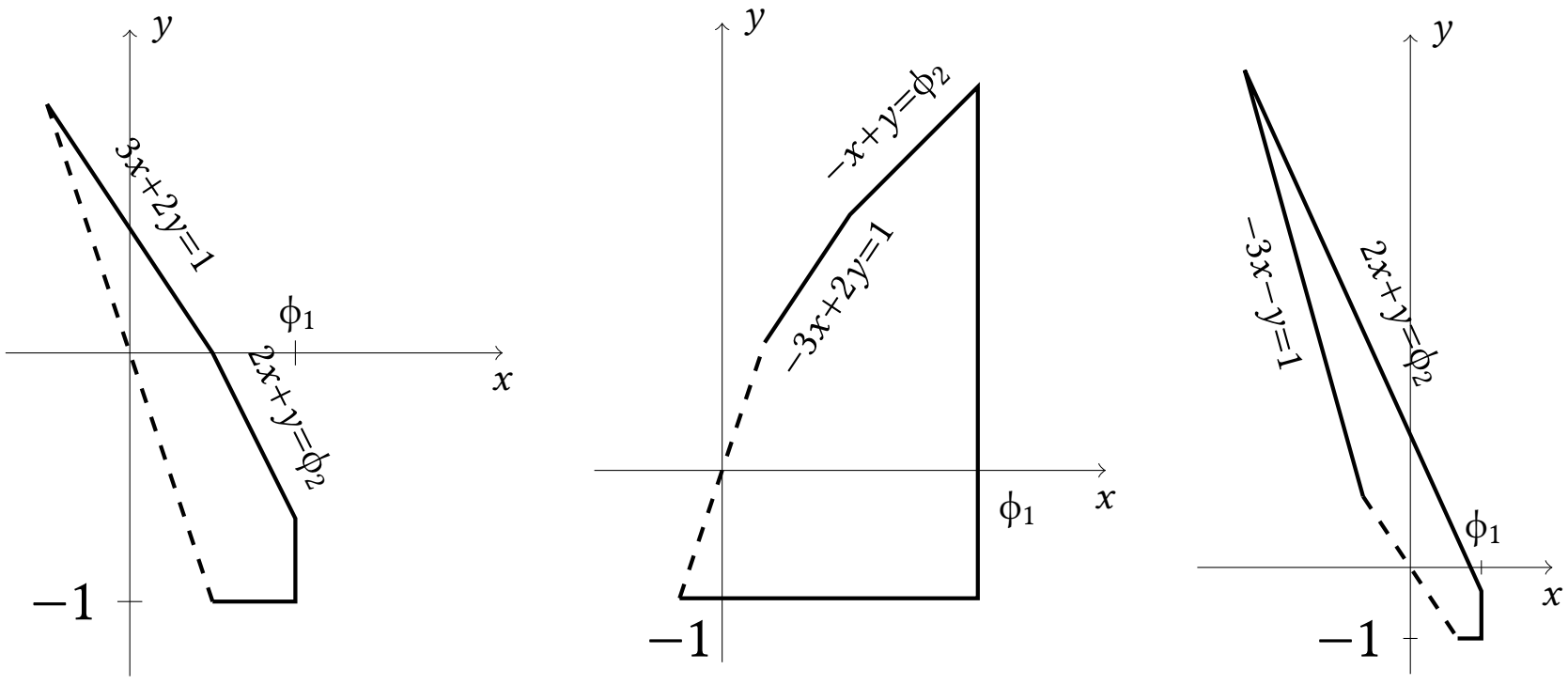
\begin{figure}[h]
      \centering
      \begin{tikzpicture}[scale=1.75]
        \draw[very thin,->] (-0.5,0) -- (1.5,0) node[below]{$\scriptstyle x$};
        \draw[very thin,->] (0,-1.3) -- (0,1.3) node[right]{$\scriptstyle y$};
        \draw[very thin] (-0.05,-1) node[left]{$-1$} -- (0.05,-1);
        \draw[very thin] (0.666,-0.05) -- node[above]{$\scriptstyle \,\phi_1$} (0.666,0.05);
        \draw[thick,dashed] (-0.333,1) -- (0.333,-1);
        \draw[thick] (0.333,-1) -- (0.666,-1) -- (0.666,-0.666) -- node[above,sloped]{$\scriptstyle 2x+y=\phi_2$} (0.333,0) -- node[above,sloped]{$\scriptstyle 3x+2y=1$}  (-0.333,1);
      \end{tikzpicture}
      \ \ \ 
      \begin{tikzpicture}[scale=0.9]
        \draw[very thin,->] (-1,0) -- (3,0) node[below]{$\scriptstyle x$};
        \draw[very thin,->] (0,-1.5) -- (0,3.5) node[right]{$\scriptstyle y$};
        \draw[thick,dashed] (-0.333,-1) node[below]{$-1$} -- (0.333,1);
        \draw (2,0) node[below right]{$\scriptstyle \phi_1$};
        \draw[thick] (-0.333,-1) -- (2,-1) -- (2,3) -- node[above,sloped]{$\scriptstyle -x+y=\phi_2$} (1,2) -- node[below,sloped]{$\scriptstyle -3x+2y=1$}  (0.333,1);
      \end{tikzpicture}
      \ \ \ 
      \begin{tikzpicture}[scale=0.5]
        \draw[very thin,->] (-3,0) -- (2,0) node[below]{$\scriptstyle x$};
        \draw[very thin,->] (0,-1.5) -- (0,7.5) node[right]{$\scriptstyle y$};
        \draw[very thin] (-0.1,-1) node[left]{$-1$} -- (0.1,-1);
        \draw[very thin] (1,-0.1) -- node[above]{$\scriptstyle \, \phi_1$} (1,0.1);
        \draw[thick,dashed] (-0.666,1) -- (0.666,-1);
        \draw[thick] (0.666,-1) -- (1,-1) -- (1,-0.333) -- node[above,sloped]{$\scriptstyle 2x+y=\phi_2$} (-2.333,7) -- node[below,sloped]{$\scriptstyle -3x-y=1$}  (-0.666,1);
      \end{tikzpicture}
      \caption{ALF Einstein-Maxwell instantons with three singular points: examples with $\ell_1\ell_2>1$ and $\ell_1\ell_2<1$ ($\ell_1<0<\ell_2$ and $\ell_2<0<\ell_1$)}
      \label{fig:polytopesl1l2n1}
    \end{figure}

The condition that if $f'_1\geq0$ then $f'_2>0$ gives $\ell_1,\ell_2\geq1$ if $\ell_1\ell_2>1$. This is the only condition of existence of a suitable polytope. Of course they all give families without Ricci flat metric. We draw the various possible forms of polytopes in figure \ref{fig:polytopesl1l2n1}. The equations of the successive edges are $y=-1$, $x=\phi_1$, $\ell_1x+y=\phi_2$, $(\ell_1\ell_2-1)x+\ell_2y=1$, and $(\ell_1\ell_2-1)x+(\ell_2-1)y=0$ for the edge at infinity. The specific values chosen are $\ell_1=\ell_2=2$ in the case $\ell_1\ell_2>1$, and $(\ell_1,\ell_2)=(-1,2)$ or $(2,-1)$ in the case $\ell_1\ell_2<1$.

\section{Polytopes generating an instanton}
\label{sec:polyt-gener-an}

\subsection{Blow-ups}
\label{sec:blow-ups}

It is obvious that a blowup (that is introducing a new edge with normal $w=v_{j-1}+v_j$ between $E_{j-1}$ and $E_j$) still satisfies the conditions of theorem \ref{thm:polytope-to-metric}, if the initial polytope satisfied them. Therefore we get the following proposition:

\begin{prop}\label{prop:blowup}
  Suppose that a polytope $P$ generates an Einstein-Maxwell instanton, that is satisfies the conditions of theorem \ref{thm:polytope-to-metric}. Then the polytopes obtained by blowing up a vertex $p_j$, where $1\leq j\leq d$, also generate Einstein-Maxwell instantons.

  The converse is true, namely the polytopes obtained by blowing down an Einstein-Maxwell polytope still generate Einstein-Maxwell instantons. \qed
\end{prop}
For example, coming back to the remarks at the end of section \ref{sec:nonzero-slope}, we obtain by blowup AF$_0$ Einstein-Maxwell instantons on $(S^2\times\mathbb{R}^2) \sharp k \overline{\mathbb{C}P^2}$ for any $k\geq0$.

\begin{rem}
  One can ask what happens when one blows down an edge, making it smaller and smaller. This can be seen by zooming by homotheties near the corresponding singular point $z_j$. On the polytope, this corresponds to zooming at the vertex $p_j$. After rescaling, it turns out that one can extract a toric metric of infinite volume given by a different ansatz which produces a scalar flat Kähler (SFK) metric from two axisymmetric harmonic functions $(U,\Phi)$, in the spirit of the ansatz that we have used in this paper (this SFK ansatz is simpler and can be established by the method of section \ref{sec:lebrun-tod-ansatz}). The resulting SFK metric is not ALE, so in particular is not the Burns metric, it looks more like the bubbles obtained by Donaldson \cite[section 6]{Don09} by a different ansatz, again built from two axisymmetric harmonic functions.

  Our SFK ansatz can be used to give an alternative simple construction, similar to that in this article, of all toric SFK metrics in complex dimension 2, for example the Calderbank-Singer metrics in \cite{CalSin04}. We did not pursue this way since toric SFK metrics are well-known, see for example \cite{Web23} and the references there.
\end{rem}

\subsection{Hirzebruch-Jung strings}
\label{sec:hirz-jung-strings}

We construct an interesting subclass of examples with infinitely many different topologies, generalizing the case $\ell_1>0, \ell_2>0$ of three singular points (section \ref{sec:case-ell_1ell_2neq1}). 
\begin{prop}\label{prop:pol-l2}
  For any $\ell_1\geq2$, ..., $\ell_{d-1}\geq2$ there exists a convex polytope $P=(p_0,...,p_{d+1})$ satisfying conditions (1)--(2) of theorem \ref{thm:polytope-to-metric}. In particular, $P$ generates a Hermitian Einstein-Maxwell instanton.
\end{prop}
The proposition is a consequence of the proposition \ref{prop:HJ} below. Other examples can be constructed by blowing up these polytopes, in the way indicated by proposition \ref{prop:blowup}.

We begin by describing a well-known method to produce these polytopes, using Hirzebruch-Jung strings which are used in toric topology (see for example \cite[section 2]{CalSin04}). Suppose $\ell_i\geq2$ are given for $1\leq i<d$. We define the vectors $(v_i)_{i=0,...,d}$ by:
\begin{equation}
  \label{eq:104}
  v_0=(0,-1), \quad v_1=(1,0), \quad v_{i+1}=\ell_iv_i-v_{i-1}.
\end{equation}
If we write $v_i=(a_i,b_i)$ then if $i=1,...,d-1$, one has
\begin{equation}
  \label{eq:105}
  \frac{b_{i+1}}{a_{i+1}} = \cfrac1{\ell_1-\cfrac1{\ell_2-\cdots\frac1{\ell_i}}}.
\end{equation}
In particular the slopes $\frac{b_i}{a_i}$ are increasing and remain smaller than $1$.

Since $\det(v_0,v_1)=1$ and $\det(v_i,v_{i+1})=-\det(v_i,v_{i-1})$ we have $\det(v_{i-1},v_i)=1$ and therefore each $(v_{i-1},v_i)$ is an integral basis of the lattice.

Since $a_0=0$, $a_1=1$ and $(a_{i+1}-a_i)-(a_i-a_{i-1})=(\ell_i-2)a_i$, we deduce that the differences $a_{i+1}-a_i$ are increasing, and in particular $(a_i)$ is strictly increasing. The same is true for the $(b_i)$.

The existence of the polytopes in proposition \ref{prop:pol-l2} is now guaranteed by:
\begin{prop}\label{prop:HJ}
  If $(v_i)$ is a Hirzebruch-Jung string as in (\ref{eq:104}) with all $\ell_i\geq2$, then there are polytopes $P$ with $v_i$ as normal vector of the edge $[p_i,p_{i+1}]$ which satisfy the conditions of theorem \ref{thm:polytope-to-metric}.
\end{prop}
\begin{proof}
  The vector $v_0+v_d=(a_d,b_d-1)$ must be normal to the edge at infinity. We can suppose that the edge at infinity contains the origin, then its equation is $a_d x+(b_d-1)y=0$. It is now an obvious exercise to draw a convex polygon with
  \begin{equation}
    \label{eq:106}
    p_0=(\frac{b_d-1}{a_d},-1), \quad p_{d+1}=(-\frac{b_d-1}{a_d},1)
  \end{equation}
  with successive normals the $v_i$ (an example is the first polygon in figure \ref{fig:polytopesl1l2n1}).
\end{proof}

\begin{rem}
  Actually these examples satisfy $-1=f'_0<f'_1<\cdots<f'_d=1$, that is the function $f(z)$ is convex. Indeed take $v_i=(a_i,b_i)$ defined by (\ref{eq:104}). Normalizing by (\ref{eq:106}), we define $f'_i$ by our formula $f'_i=\langle v_i,p_{d+1} \rangle$. We rewrite $f'_i$ as
  \begin{equation}
    \label{eq:107}
    a_df'_i = \det(v_0,v_i) + \det(v_d,v_i) =: \alpha_i + \beta_i.
  \end{equation}
  We have $\alpha_0=0$, $\alpha_1=1$ and $\alpha_{i+1}=\ell_i\alpha_i-\alpha_{i-1}$, which implies as above that $(\alpha_i)$ is strictly increasing. Similarly $\beta_d=0$, $\beta_{d-1}=-1$ and $\beta_{i-1}=\ell_i\beta_i-\beta_{i+1}$, which also implies that $(\beta_i)$ is strictly increasing. Therefore $(f'_i)$ is strictly increasing.
\end{rem}

\bibliographystyle{alpha}
\bibliography{biblio,biquard,EM}

\begin{thebibliography}{{Don}09}

\bibitem[AD25]{AraDun25}
Bernardo Araneda and Maciej Dunajski.
\newblock {New Asymptotically Flat Einstein-Maxwell Instantons}.
\newblock {\em Phys. Rev. Lett.}, 135:241501, Dec 2025.

\bibitem[AM19]{ApoMas19}
Vestislav Apostolov and Gideon Maschler.
\newblock Conformally {K{\"a}hler}, {Einstein}-{Maxwell} geometry.
\newblock {\em J. Eur. Math. Soc. (JEMS)}, 21(5):1319--1360, 2019.

\bibitem[Apo22]{Apo22}
Vestislav Apostolov.
\newblock {The {K{\"a}hler} geometry of toric manifolds}.
\newblock {arXiv}:2208.12493, 2022.

\bibitem[BG23]{BiqGau23}
Olivier Biquard and Paul Gauduchon.
\newblock On toric {Hermitian} {ALF} gravitational instantons.
\newblock {\em Commun. Math. Phys.}, 399(1):389--422, 2023.

\bibitem[Bri64]{Bri64}
Dieter~R. Brill.
\newblock Electromagnetic fields in a homogeneous, nonisotropic universe.
\newblock {\em Phys. Rev. (2)}, 133:B845--B848, 1964.

\bibitem[CS04]{CalSin04}
David M.~J. Calderbank and Michael~A. Singer.
\newblock Einstein metrics and complex singularities.
\newblock {\em Invent. Math.}, 156(2):405--443, 2004.

\bibitem[CT11]{CheTeo11}
Yu~Chen and Edward Teo.
\newblock A new {AF} gravitational instanton.
\newblock {\em Phys. Lett. B}, 703(3):359--362, 2011.

\bibitem[Del88]{Del88}
Thomas Delzant.
\newblock Hamiltoniens p\'eriodiques et images convexes de l'application
  moment.
\newblock {\em Bull. Soc. Math. France}, 116(3):315--339, 1988.

\bibitem[{Don}09]{Don09}
Simon~K. {Donaldson}.
\newblock {Constant scalar curvature metrics on toric surfaces}.
\newblock {\em {Geom. Funct. Anal.}}, 19(1):83--136, 2009.

\bibitem[{LeB}91]{LeB91b}
Claude {LeBrun}.
\newblock {Explicit self-dual metrics on ${\mathbb{C}}{\mathbb{P}}_ 2\#\cdots
  \#{\mathbb{C}}{\mathbb{P}}_ 2$}.
\newblock {\em {J. Differ. Geom.}}, 34(1):223--253, 1991.

\bibitem[LeB15]{LeB15}
Claude LeBrun.
\newblock The {Einstein}-{Maxwell} equations, {K{\"a}hler} metrics, and
  {Hermitian} geometry.
\newblock {\em J. Geom. Phys.}, 91:163--171, 2015.

\bibitem[LS25]{LiSun25}
Mingyang Li and Song Sun.
\newblock Gravitational instantons and harmonic maps.
\newblock {arXiv}:2507.15284, 2025.

\bibitem[Tod26a]{Tod26b}
Paul Tod.
\newblock One-sided type-{D} metrics with an aligned {Einstein}-{Maxwell}
  field.
\newblock {\em New York J. Math.}, 32:303--320, 2026.

\bibitem[Tod26b]{Tod26a}
Paul Tod.
\newblock One-sided type-{D} {Ricci}-flat metrics.
\newblock {\em New York J. Math.}, 32:282--302, 2026.

\bibitem[Web23]{Web23}
Brian Weber.
\newblock Analytic classification of toric {K{\"a}hler} instanton metrics in
  dimension 4.
\newblock {\em J. Geom.}, 114(3):35, 2023.

\end{thebibliography}

\end{document}